\documentclass[11pt,a4paper]{article}
\usepackage[hmargin=23mm,vmargin=23mm]{geometry}
\usepackage{amsmath,amssymb,amsthm,mathtools,bm}
\usepackage[T1]{fontenc}
\usepackage{lmodern}
\DeclareMathSizes{9.5}{10}{7}{5}
\usepackage{array,booktabs,capt-of}
\usepackage{tikz}
\usepackage[hidelinks]{hyperref}
\hypersetup{pdftitle={Zermelo's Objection, Boltzmann's Reply: Noncommuting Limits for Hard Spheres},pdfauthor={Hossein Gorji and Seyed M. S. Yazdanparast}}
\newtheorem{theorem}{Theorem}
\newtheorem{lemma}[theorem]{Lemma}
\newtheorem{proposition}[theorem]{Proposition}
\newtheorem{corollary}[theorem]{Corollary}

\newcommand{\EE}{\mathbb E}
\newcommand{\RR}{\mathbb R}
\newcommand{\TT}{\mathbb T}
\newcommand{\dd}{\,\mathrm d}
\title{\vspace{-26pt}Zermelo's Objection, Boltzmann's Reply: \\ Noncommuting Limits for Hard Spheres}
\author{%
  Hossein Gorji\textsuperscript{1,2,*} \quad\&\quad Seyed M. S. Yazdanparast\textsuperscript{2}
  \\[5pt]
  \footnotesize\textsuperscript{1}\,Laboratory for Computational Engineering, Empa, 8600 D\"ubendorf, Switzerland\\[2pt]
  \footnotesize\textsuperscript{2}\,Section of Mathematics, \'Ecole polytechnique f\'ed\'erale de Lausanne (EPFL), 1015 Lausanne, Switzerland\\ 
  \footnotesize\textsuperscript{*}\,Corresponding author\enspace
  \href{mailto:mohammadhossein.gorji@empa.ch}{\texttt{mohammadhossein.gorji@empa.ch}}%
}
\date{\today}
\begin{document}
\maketitle
\vspace{-19pt}

\begin{abstract}
Can a dilute gas return to its initial macroscopic state after relaxing?
For hard disks and spheres on a torus, we study returns to a sufficiently
small weak neighbourhood of a homogeneous nonequilibrium velocity profile.
The long-time estimates of Deng, Hani and Ma allow us to select a
set of particle numbers whose grand-canonical probability tends to
one. For each such number we prescribe an arbitrary energy in
the fluctuation window. For a gas prepared in the neighbourhood,
the probability of returning after a strict kinetic entropy increase
tends to zero in the Boltzmann--Grad limit, even under continuous
observation up to time $(\log|\log\varepsilon|)^{1/4}$ for diameter
$\varepsilon$. At finite size, absolute continuity transfers
Poincar\'e recurrence from the microcanonical measure to the
prepared ensemble. Thus the kinetic and infinite observation time
limits do not commute. For $n$ particles and any fixed sampling interval,
a return occurs by time $\exp(cn)$ with probability tending to one
whenever $c$ exceeds the relative entropy of the initial profile
with respect to the Maxwellian of matching momentum and energy. Reconstructing the microscopic ensemble from the one-particle
distribution predicted by the Boltzmann equation, while preserving
particle number and total energy, yields the same limiting marginals
of every fixed order. At each fixed time, the relative entropy of
the evolved $n$-particle law with respect to its reconstruction on
the same energy shell, normalized by $n$, converges to the kinetic
entropy gain in units of Boltzmann's constant. Whenever this gain is positive, the total
variation distance tends to one.
\end{abstract}

\begingroup\small

\par
\endgroup

\section{Introduction and main results}

The Boltzmann equation describes how free transport and binary
collisions change the one-particle distribution of a dilute gas.
For a spatially homogeneous gas of hard spheres, the velocity density
satisfies $\partial_t g_t=\alpha Q(g_t,g_t)$, where $Q$ describes
elastic collisions and $\alpha>0$ sets the collision rate.
Under the assumption of \emph{molecular chaos}, the collision
operator weights incoming pairs by the product $g_t(v)g_t(w)$
times the collision kernel. The assumption concerns incoming
velocities because collisions can correlate the outgoing velocities
\cite[Sections~2.1--2.2, Remark~2.2.1]{GST}.
For sufficiently regular solutions, Boltzmann's $H$-theorem
\cite{Boltz1872,GST} states that $\mathcal H(g_t)$ is nonincreasing.
Equivalently, the kinetic entropy per particle is nondecreasing.
Up to an additive constant in the entropy, these quantities are
\[
 \mathcal H(g)=\int_{\RR^d}g(v)\log g(v)\dd v,\qquad
 S_{\rm kin}(g)=-k_{\rm B}\mathcal H(g),
\]
where $k_{\rm B}$ is Boltzmann's constant.

Boltzmann's $H$-theorem of 1872 was among the earliest attempts
to explain the second law of thermodynamics in terms of molecular
collisions. The apparent conflict between the reversibility of
each collision and the irreversibility of macroscopic relaxation
became a central issue in the debate over the foundations of
statistical mechanics at the turn of the twentieth century.
In 1876, while studying thermal equilibrium in a gravitational
field, Loschmidt \cite[p.~139]{Loschmidt1876} observed that reversing
all molecular velocities at a given instant would cause the molecules
to retrace their paths. A gas approaching equilibrium would
then move away from it. This is Loschmidt's reversibility paradox.
The same reversal
turns correlations between outgoing particles into correlations
between incoming particles, precisely where the Boltzmann equation
assumes molecular chaos.

Zermelo's recurrence objection of 1896 \cite{Zermelo1896} raises a
different question. If a gas is left to itself, does it eventually
revisit its initial macrostate? The hard-sphere flow preserves
microcanonical probability on each positive energy shell. By
Poincar\'e recurrence \cite{Poincare1890,VO}, almost every initial
point of a measurable macrostate revisits it infinitely often.
Yet after a strict drop the Boltzmann $H$-functional stays below
its initial value. In his reply, Boltzmann \cite{Boltz1896}
distinguished the behaviour of a large gas over a finite interval
from that of a finite gas observed for arbitrarily long times. He illustrated recurrence by considering a gas initially confined to one corner of a vessel. In the appendix to his reply, he gave a heuristic estimate of the time required for the approximate recurrence of the entire microscopic state of one cubic centimetre of air. Our concern here is with a considerably weaker notion of recurrence, requiring only that the empirical velocity distribution return to a neighbourhood of its initial profile.

Our macrostate is a weak neighbourhood of the initial velocity
profile $g_0$. A basic neighbourhood specifies tolerances for
finitely many empirical averages. The essential measurement here
is a cutoff applied to the entire function
\[
                    \log g_0(v)+\beta |v|^2/2,\qquad \beta>0 .
\]
The energy term contributes a constant before truncation.
At fixed mean energy, $\mathcal H$ differs from relative entropy
with respect to a Gaussian by a constant and is therefore weakly
lower semicontinuous. A strict decrease in $\mathcal H$ places the later
profiles outside some neighbourhood of $g_0$. The variational
formula for relative entropy gives one bounded observable that
separates $g_0$ from all these profiles. It can be evaluated on
the atomic empirical distribution of the gas.

\paragraph{Relation with the second law.}
In the Boltzmann--Grad limit, after a strict entropy increase, the
probability of seeing the original velocity profile within the specified
tolerances tends to zero on every fixed subsequent interval. At each
finite size, almost every trajectory starting in the neighbourhood
eventually returns. The order in which the gas and the observation
interval grow determines which prediction applies.

How much information is lost when the gas is described by its
one-particle profile? We compare the evolved ensemble with a gas
prepared afresh from the Boltzmann (one-particle) density at the observation time,
with the same hard-core exclusion and total energy. Observations of
any fixed number of labelled particles have the same limiting law
in both gases. Their full relative entropy per particle, however,
converges to the increase in kinetic entropy divided by $k_{\rm B}$.
As soon as this increase is positive, a measurement of the full
configuration can distinguish the two ensembles with both error
probabilities tending to zero.

\paragraph{Reconstruction and correlations.}
Bodineau, Gallagher, Saint-Raymond and Simonella
\cite[p.~7]{BGSSsurvey} discuss the connection between entropy
production and the growth of correlations. Wang and Li
\cite[Theorems~B.1 and~C.1]{WL} quantify this connection for a
spatially inhomogeneous hard-sphere gas in $\RR^3$ over a short time
interval. They relate the increase in two information costs to
kinetic entropy production. The first uses a Poisson reference.
The second optimizes independent sampling while retaining the
distribution of the particle number.

Here we fix the particle number and energy of the gas in the return
experiment. Independent sampling from a velocity density assigns
zero probability to that energy shell, so the relative entropy of
the evolved law with respect to such a product would be infinite.
We therefore impose the same exact energy and hard-core exclusion
on the reconstruction. This comparison isolates the information
lost at each fixed time even when both constraints are known.
The local limit argument for conditioned products in
Lemma~\ref{lem:energy} has precedents in the study of entropic chaos
by Carlen et al.\ \cite[Theorem~9]{CCLRLV} on the Kac sphere and by
Carrapatoso \cite{Carra} with both energy and momentum fixed.

\paragraph{Two classical precedents.}
On the Kac ring \cite[Section~6, (6.1)--(6.5)]{DBP} with all spins
initially positive and independent scatterers of density
$p\in(0,1/2)$, the mean spin converges in probability at fixed step
$j$ to $(1-2p)^j$. Only overlapping blocks of $j$ scatterers contribute
to its variance, which is $O(j/n)$. Every configuration returns after
$2n$ steps. In the Ehrenfest model \cite[p.~179]{BH}, particles
switch urns independently at rate $1/2$. Starting on one side,
the normalized imbalance converges at fixed $t$ to $\exp(-t)$,
while the finite chain sampled at any positive spacing is
irreducible. In either model, fix finitely many positive sampling
times. A sufficiently small neighbourhood of the initial value is
missed at all these times with probability tending to one, yet
revisited almost surely at finite size.

\paragraph{Macroscopic evolution and molecular chaos.}
De Roeck, Maes and Neto\v{c}n\'y
\cite[Propositions~3.1--3.2 and (3.20)]{DRMN} and Maes, Neto\v{c}n\'y
and Shergelashvili \cite[Sections~12.1--12.2]{MNS} relate autonomous
macroscopic evolution to entropy inequalities and concentration
at finitely many times. For a freely expanding gas of independent
particles, De Bi\`evre and Parris \cite[Theorem~4.1]{DBP} control
the fraction of particles in a spatial cell at equally spaced late
observations. Under their decay assumption (4.1), their bound on
the probability of any observed deviation from equilibrium grows
linearly with the number of observations and decays exponentially
with the number of particles.
For hard spheres the collisions themselves generate correlations.
The distinction between incoming and outgoing pairs is central to
the discussion of irreversibility in \cite[Remark~2.2.1]{GST} and
\cite[Sections~2, 5--6]{DL}.

\paragraph{Time of validity of the kinetic description.}
Lanford's derivation \cite{Lanford1975,Lanford1976} establishes
derivation of the Boltzmann equation in the low-density limit for a short time.
Lanford subsequently distinguished validity on arbitrarily
large fixed intervals from control of the approximation uniformly
in time \cite[Remarks~3--4 following the theorem]{Lanford1976}. This distinction is particularly relevant here. A short
interval of kinetic validity permits a corresponding bound on
returns, but leaves the subsequent limit $T\to\infty$ open.
Bodineau, Gallagher, Saint-Raymond and Simonella obtained
short-time path large deviations away from equilibrium
\cite[Theorem~3]{BGSSLD} and long-time fluctuation estimates
at equilibrium in dimensions $d\ge3$
\cite[Theorem~1.3 and Remark~1.2]{BGSSeq}. Equilibrium excludes
the strict decrease in $\mathcal H$ used here.

For the nonequilibrium solutions considered here, the collision
estimates of Deng, Hani and Ma (DHM) \cite{DHMfull,DHM} reach
\emph{every fixed finite horizon}. For accounts of the derivation
and its relation to fluid limits, see \cite{BGSSsurvey,DengICM}.
The DHM torus theorem \cite[Theorem~1]{DHM} controls correlation
functions for a grand-canonical preparation. For that preparation,
the first two correlation estimates and recurrence already give the
sampled return result. We ask what can be inferred for a gas with
a fixed number of particles and a specified total energy, observed
continuously.

\paragraph{From the ensemble to an isolated gas.}
There are two different conditioning problems. An estimate averaged
over particle numbers can fail at an individual number. We extract
one set of numbers whose grand-canonical probability tends to one and apply it to all the measurements used below. Once a number
in this set is chosen, it stays fixed. The second conditioning is
on an exact energy shell, which has probability zero under
independent velocities. A
radial comparison transfers the estimates to \emph{every} energy in
the fluctuation window, including its centre. Rescaling velocities
also shifts collision times. We control the fraction of particles
involved in collisions during a short interval, both to compensate
for this shift and to detect visits between successive observations.

For the reverse order of limits we keep the system finite. The
preparation is out of equilibrium. We apply recurrence to the
invariant microcanonical measure and transfer its almost-sure
conclusion by absolute continuity. Kac's formula \cite{Kac1947}
concerns the mean first return under the conditioned invariant law
\cite[Theorem~1.2.2]{VO}. To bound the delayed return time under
the actual preparation, we combine its density on the shell with
the restriction imposed by conservation of momentum.

\subsection{Microscopic dynamics and initial preparation}
\label{sec:micro_init}
Let $d=2$ or $3$. We place $n$ hard spheres of unit mass and diameter
$0<\varepsilon<1/2$ on the unit torus $\TT^d$. A single particle has state
$(x,v)\in E=\TT^d\times\RR^d$. Write $x_{1:n}=(x_1,\ldots,x_n)$ and
$v_{1:n}=(v_1,\ldots,v_n)$ for the lists of positions and velocities.
We identify the microscopic state $\omega=(x_{1:n},v_{1:n})$ with
$(\omega_1,\ldots,\omega_n)\in E^n$, where $\omega_i=(x_i,v_i)$.
The admissible positions and their volume are
\[
 \mathcal D_n=\{x_{1:n}:\operatorname{dist}_{\TT^d}(x_i,x_j)>\varepsilon
                    \text{ for all } i<j\},\qquad
 \mathcal Z_{\varepsilon,n}=\int\mathbf1_{\mathcal D_n}\dd x_{1:n} .
\]
We assume $\mathcal Z_{\varepsilon,n}>0$ and denote normalized volume
on $\mathcal D_n$ by $X_{\varepsilon,n}$. The Hamiltonian and the total
momentum are
\[
 k(v)=\tfrac12|v|^2,\qquad H_n=\sum_{i=1}^n k(v_i),\qquad
 J_n=\sum_{i=1}^n v_i .
\]
For $e>0$, let $\Sigma_e$ consist of the states in
$\mathcal D_n\times\{v_{1:n}:H_n=e\}$ together with regular contact
states at the same energy, using the post-impact velocities.
The uniform microcanonical probability $\sigma_e$ is the product of
$X_{\varepsilon,n}$ and uniform probability on the velocity sphere
of radius $\sqrt{2e}$. Contact states have zero measure.
Write $\Phi^t$ for the elastic flow on regular trajectories.
Section~\ref{sec:shell} proves invariance of $\sigma_e$ at every $e>0$.

\paragraph{Preparation.}
Let $g_0$ be a strictly positive continuous probability density on
$\RR^d$ with finite second moment. A preparation
with velocity profile $g_0$ on this shell has law
\begin{equation}\label{eq:prepared}
 \dd P_e=L_e\dd\sigma_e,\qquad
 L_e=\frac{G_n}{\int G_n\dd\sigma_e},\qquad
 G_n(v_{1:n})=\prod_{i=1}^n g_0(v_i).
\end{equation}
The constraint $H_n=e$ couples the velocities even though the
density in \eqref{eq:prepared} has product form relative to
$\sigma_e$. Equivalently, the velocity law is the surface
disintegration of the product density at energy $e$. We denote
the mean velocity, mean energy and internal energy per particle of
the profile $g_0$ by
\[
 u=\int v g_0(v)\dd v,\quad \bar e=\int k(v)g_0(v)\dd v,\quad
 r_0=\bar e-\tfrac12|u|^2>0 .
\]
In the kinetic limit we take $\varepsilon\downarrow0$ with
$n=n(\varepsilon)$ and $e=e(\varepsilon)$ satisfying
\begin{equation}\label{eq:scaling}
 n\varepsilon^{d-1}\xrightarrow[\varepsilon\downarrow0]{}\alpha>0,\qquad
 |e-n\bar e|\le B\sqrt n,\qquad 0\le B<\infty .
\end{equation}
For fixed $\alpha$ and $B$, this implies $n\to\infty$ and
$e/n\to\bar e$ as $\varepsilon\downarrow0$. Under independent sampling
from $g_0$, the total energy fluctuates on the scale $\sqrt n$.
Indeed, for $V\sim g_0(v)\dd v$, (K3) and positivity of $g_0$ give
$0<\operatorname{Var}(k(V))<\infty$. To describe the admissible particle numbers,
set $\lambda=\alpha\varepsilon^{-(d-1)}$ and
$\mathcal Z_{\varepsilon,0}=1$. The grand-canonical preparation
of \cite[Definition~1.3]{DHM} assigns particle numbers the weights
\[
 \pi_\varepsilon(n)=
 \frac{\lambda^n\mathcal Z_{\varepsilon,n}}{n!\,\Xi_\varepsilon},
 \qquad
 \Xi_\varepsilon=\sum_{j\ge0}\frac{\lambda^j}{j!}
                    \mathcal Z_{\varepsilon,j}.
\]
The factor $\mathcal Z_{\varepsilon,n}$ records hard-core exclusion.
We use these weights to quantify the size of the set of admissible
particle numbers. All probabilities on a shell refer to a fixed
pair $(n,e)$.

\paragraph{Collision operator and kinetic assumptions.}
At contact let the unit normal $\widehat r\in\mathbb S^{d-1}$ point from the centre of the
particle with incoming velocity $v$ to that of the particle with velocity $w$.
In the parametrization of \cite[(1.15)]{DHM}, write
$c=(v-w)\cdot\widehat r$, $v'=v-c\widehat r$, $w'=w+c\widehat r$.
With $c_+=\max(c,0)$ and surface area measure $\dd\widehat r$, put
\[
 Q(f,f)(v)=\int_{\RR^d}\int_{\mathbb S^{d-1}}
 c_+\big[f(v')f(w')-f(v)f(w)\big]\dd\widehat r\dd w .
\]
We make the following assumptions.
\begin{enumerate}
\setlength{\itemsep}{2pt}
\item[(K1)] The strictly positive probability density $g_0$ belongs
to $C^2(\RR^d)$, has finite second moment and satisfies
$\nabla^2\log g_0\succeq-K_0 I_d$ for some $K_0\ge0$.
\item[(K2)] There is a global nonnegative mild solution
$g\in C([0,\infty);L^1(\RR^d))$. Here $Q(g_t,g_t)$ is locally
integrable in time with values in $L^1$, and
\[
 g_t=g_0+\alpha\int_0^t Q(g_s,g_s)\dd s
 \quad\text{in }L^1\quad(t\ge0).
\]
The solution conserves mass, momentum and energy.
\item[(K3)] For some $C,a>0$, $g_t(v)\le C\exp(-a|v|^2)$
for every $t\ge0$ and almost every $v$.
\item[(K4)] With $0\log 0=0$, $\mathcal H(g_t)$ is nonincreasing
and $\mathcal H(g_{t_*})<\mathcal H(g_0)$ for some $t_*>0$.
\end{enumerate}
The curvature bound controls rescaling between shells. The Gaussian
bound gives finite entropy and supplies the velocity weight in the
collision estimates. The strict decrease in $\mathcal H$ determines the measurement
used to test for a return. The \hyperref[sec:class]{Appendix} verifies
(K1)--(K4) in both dimensions.

\paragraph{Observation.}
The kinetic law on $E$ is $\mu_t=\dd x\,g_t(v)\dd v$.
Equip $\mathcal P(\RR^d)$ with the weak topology of integration
against bounded continuous functions. Write $\nu(f)=\int f\dd\nu$.
For $1\le i\le n$ the particle and velocity projections are
\[
 \operatorname{pr}_i:E^n\to E,\quad \omega\mapsto\omega_i=(x_i,v_i),
 \qquad
 \operatorname{pr}_v:E\to\RR^d,\quad (x,v)\mapsto v .
\]
The velocity map $V_i=\operatorname{pr}_v\circ\operatorname{pr}_i$ satisfies $V_i(\omega)=v_i$. Set
\[
 \widehat g_n(\omega)=\frac1n\sum_{i=1}^n\delta_{V_i(\omega)},\qquad
 C_e=\{\omega\in\Sigma_e:\widehat g_n(\omega)\in\mathcal U\},
\]
where $\mathcal U$ is a fixed weakly open neighbourhood of
$g_0(v)\dd v$. This measurable set $C_e$ is the same under both laws.
For a bounded Lipschitz velocity test $\phi$ write
\[
 m(t)=\int\phi g_t\dd v,\qquad
 Z(t,\omega)=\widehat g_n(\Phi^t\omega)(\phi).
\]
Put $p_e=P_e(C_e)$ and, whenever $p_e>0$,
let $Q_e=P_e(\cdot\mid C_e)$. For a sampling interval $\Delta>0$
let $j_*=\lceil t_*/\Delta\rceil$ and $h=j_*\Delta$. The return
times for continuous and discrete observation are, respectively,
\[
 \tau^{\rm c}=\inf\{t\ge t_*:\Phi^t\omega\in C_e\},\qquad
 \tau^\Delta=\inf\{j\Delta:j\ge j_*,\ j\in\mathbb N,\
                                  \Phi^{j\Delta}\omega\in C_e\}.
\]
We use the convention $\inf\varnothing=\infty$. A return is a
visit at or after $t_*$, irrespective of whether an earlier exit
has been observed. The delay excludes the trivial
visit at time zero. All probabilities are taken
over initial configurations, with the subsequent evolution
determined by $\Phi^t$.

\paragraph{Relative entropy and equilibrium.}
For probability measures $\rho$ and $\widetilde\rho$ on the same
measurable space, define their relative entropy by
$D(\rho\Vert\widetilde\rho)=\int\log(\dd\rho/\dd\widetilde\rho)\dd\rho$
if $\rho\ll\widetilde\rho$, and by $+\infty$ otherwise.
We use the same notation for densities.
Let $M$ be the Maxwellian with the momentum and energy of $g_0$,
\[
 M(v)=(2\pi\Theta)^{-d/2}\exp\!\left(-\frac{|v-u|^2}{2\Theta}\right),
 \qquad \Theta=2r_0/d,\qquad
 s(r)=\frac d2\log\!\left(\frac{4\pi\exp(1)r}{d}\right)\quad(r>0).
\]
Since $\log M$ is a linear combination of collision invariants,
$\int g_t\log M\dd v=\mathcal H(M)=-s(r_0)$. Thus
\[
 D(g_t\Vert M)=\mathcal H(g_t)+s(r_0),\qquad
 D_0:=D(g_0\Vert M)=\mathcal H(g_0)+s(r_0)>0 .
\]
Positivity follows from (K4) and nonnegativity of relative entropy.
In particular, the entropy deficit $D_0$ accounts for conserved
momentum even though the preparation fixes only the energy.

\subsection{Probability measures and their physical meaning}\label{sec:measures}
Table~\ref{tab:measures} relates a measurement on one gas to an ensemble average
and a kinetic prediction. We write $(F_\#\rho)(A)=\rho(F^{-1}(A))$.
On $\Sigma_e$ we take $n\ge2$ and $e>0$.

\medskip
\noindent\begin{minipage}{\linewidth}
\centering
\small
\setlength{\tabcolsep}{5pt}
\renewcommand{\arraystretch}{1.06}
\begin{tabular}{@{}>{\raggedright\arraybackslash}p{.207\linewidth}>{\raggedright\arraybackslash}p{.364\linewidth}>{\raggedright\arraybackslash}p{\dimexpr.429\linewidth-4\tabcolsep\relax}@{}}
\toprule
\textbf{Measure} & \textbf{Mathematical definition} & \textbf{Physical meaning}\\
\midrule
\multicolumn{3}{@{}l}{\textit{One-particle observations and kinetic theory}}\\[3pt]
Empirical velocity measure &
$\widehat g_n(\omega)=\frac1n\sum_{i=1}^n\delta_{V_i(\omega)}$ &
Each particle in one configuration contributes mass $1/n$ at its velocity.\\\addlinespace[4pt]
One-particle marginal &
$\rho^{(1)}=(\operatorname{pr}_1)_\#\rho\in\mathcal P(E)$ for $\rho\in\mathcal P(E^n)$ &
Joint law of the position and velocity of particle $1$ under $\rho$.\\\addlinespace[4pt]
Kinetic one-particle law &
$\mu_t=\dd x\,g_t(v)\dd v$ on $E$, with $\dd x$ uniform on $\TT^d$ &
The Boltzmann prediction for one particle at time $t$.\\\addlinespace[4pt]
Maxwellian &
$M(v)\dd v=\mathcal N(u,\Theta I_d)$ &
Equilibrium velocity law with the mean momentum and energy of $g_0$.\\
\midrule
\multicolumn{3}{@{}l}{\textit{Sampling the initial gas}}\\[3pt]
Particle count $N$ &
$\pi_\varepsilon(n)=\dfrac{\lambda^n\mathcal Z_{\varepsilon,n}}{n!\,\Xi_\varepsilon}$ &
Probability of $n$ particles after accounting for exclusion.\\\addlinespace[4pt]
Position law &
$X_{\varepsilon,n}=\dfrac{\mathbf1_{\mathcal D_n}\dd x_{1:n}}{\mathcal Z_{\varepsilon,n}}$ &
All admissible configurations of centres have equal density.\\\addlinespace[4pt]
Preparation at fixed $n$ &
$\mathbb P^{[n]}=X_{\varepsilon,n}\otimes(g_0\dd v)^{\otimes n}$ &
Velocities are independent with density $g_0$. Total energy is random.\\\addlinespace[4pt]
Grand-canonical law &
$\mathbb G_\varepsilon=\sum_{n:\pi_\varepsilon(n)>0}\pi_\varepsilon(n)\mathbb P^{[n]}$ &
Draw $N$ once, then sample the gas at that count. For $N=0$ the gas is empty.\\
\midrule
\multicolumn{3}{@{}l}{\textit{Laws on the same energy shell $\Sigma_e$}}\\[3pt]
Microcanonical measure &
$\sigma_e=X_{\varepsilon,n}\otimes\mathrm{Unif}\{H_n=e\}$ &
Invariant law at fixed energy, with no constraint on total momentum.\\\addlinespace[4pt]
Preparation at fixed energy &
$\dfrac{\dd P_e}{\dd\sigma_e}=L_e
=\dfrac{\prod_i g_0(v_i)}{\int\prod_i g_0(V_i)\dd\sigma_e}$ &
The gas is prepared with $g_0$ at energy $e$. This constraint couples the velocities.\\\addlinespace[4pt]
Conditioned preparation &
$Q_e=P_e(\,\cdot\mid C_e)$, where $C_e=\{\widehat g_n\in\mathcal U\}$ and $p_e>0$ &
Start the return experiment with the empirical measure in $\mathcal U$.\\\addlinespace[4pt]
Evolved laws &
$P_{e,t}=(\Phi^t)_\#P_e$ and $Q_{e,t}=(\Phi^t)_\#Q_e$ &
Evolve the two initial ensembles by the same deterministic flow.\\\addlinespace[4pt]
Microcanonical reconstruction &
$\dfrac{\dd R_{e,t}}{\dd\sigma_e}=
\dfrac{\prod_i g_t(v_i)}{\int\prod_i g_t(V_i)\dd\sigma_e}$ &
Rebuild the gas on the same shell from $g_t$. Initially $R_{e,0}=P_e$.\\
\bottomrule
\end{tabular}
\captionof{table}{Probability laws for a homogeneous gas of hard spheres.}\label{tab:measures}
\end{minipage}

\medskip
\noindent
Let $A$ be a ball in velocity space. In one gas, $\widehat g_n(\Phi^t\omega)(A)$
is the fraction of particles with velocity in $A$ at time $t$.
Particle $1$ has velocity law $\nu_{\varepsilon,t}=(\operatorname{pr}_v)_\#Q_{e,t}^{(1)}=(V_1)_\#Q_{e,t}$.
By exchangeability,
\[
 \EE_{Q_e}\!\left[\widehat g_n(\Phi^t\omega)(A)\right]
   =Q_{e,t}^{(1)}(\TT^d\times A)=\nu_{\varepsilon,t}(A)
   \xrightarrow[\varepsilon\downarrow0]{}\int_A g_t(v)\dd v .
\]
The equalities hold at finite $n$. The limit follows at fixed $t$ for
the pairs $(n,e)$ of Theorem~\ref{thm:info}, since $\partial A$ has zero
Lebesgue measure.

Theorem~\ref{thm:main} uses $\pi_\varepsilon$ to measure the probability of
selecting an admissible particle number. Once $n$ and $e$ are fixed,
$Q_e$ governs the return experiment. The relation $Q_e\ll P_e\ll\sigma_e$
transfers almost-sure recurrence from the invariant law to this
preparation. Theorem~\ref{thm:info} compares the evolved law $Q_{e,t}$
with $R_{e,t}$, reconstructed from $g_t$ on the same shell.

\subsection{Main results}\label{sec:main}
\paragraph{Choice of the neighbourhood.}
Fix $\beta>0$ and set $\ell(v)=\log g_0(v)+\beta k(v)$.
Take a smooth cutoff $0\le\chi_R\le1$ equal to one for $|v|\le R$
and zero for $|v|\ge 2R$. Choose $R$ sufficiently large and fix
\[
 \phi=\chi_R\ell,\qquad Z_\phi=\int_{\RR^d}\exp(\phi-\beta k)\dd v,
 \qquad
 \delta=\frac{m(0)-\log Z_\phi-\beta\bar e-\mathcal H(g_{t_*})}{3}>0 .
\]
Lemma~\ref{lem:sep} justifies this choice. The same variational
margin determines both the tolerance and the probability estimate
in \eqref{eq:two}. Set
\[
 \mathcal U_*=\{\nu\in\mathcal P(\RR^d):|\nu(\phi)-m(0)|<\delta\}.
\]

\paragraph{The return experiment.}
For sets $\mathcal S_\varepsilon$ of particle numbers define
\[
 \mathcal I_\varepsilon(B)=
 \{(n,e): n\in\mathcal S_\varepsilon,\ e>0,\ |e-n\bar e|\le B\sqrt n\},
 \qquad T_\varepsilon=(\log|\log\varepsilon|)^{1/4}.
\]
\paragraph{Parameters in the limits.}
In the kinetic limit $\varepsilon\downarrow0$ we compare different gases.
A supremum or infimum over $\mathcal I_\varepsilon(B)$ ranges over
all selected counts and all energies in the window at that diameter,
with $B$ fixed. In the observation limit $T\to\infty$ we follow each
gas at fixed $\varepsilon$, $n$ and $e$. The joint regime uses a
deadline $T_\varepsilon$ that tends to infinity as $\varepsilon\downarrow0$
within the range of \cite[Theorem~1]{DHM}.

\begin{theorem}[Macroscopic returns on a prescribed energy shell]\label{thm:main}
Assume (K1)--(K4). There exist sets
$\mathcal S_\varepsilon\subseteq\{n\ge2:\pi_\varepsilon(n)>0\}$ such that
\begin{equation}\label{eq:counts}
 \pi_\varepsilon(\mathcal S_\varepsilon)\xrightarrow[\varepsilon\downarrow0]{}1,\qquad
 \sup_{n\in\mathcal S_\varepsilon}|n/\lambda-1|\xrightarrow[\varepsilon\downarrow0]{}0 .
\end{equation}
Fix $0\le B<\infty$, $\Delta>0$ and any weakly open $\mathcal U$ with
$g_0(v)\dd v\in\mathcal U\subseteq\mathcal U_*$. For each pair in
$\mathcal I_\varepsilon(B)$ put
$F_{\varepsilon,n,e}(T)=Q_e(\tau\le T)$ when $p_e>0$, with
$\tau=\tau^{\rm c}$ or $\tau^\Delta$.
The initial macrostate satisfies
\begin{equation}\label{eq:two}
 \inf_{\mathcal I_\varepsilon(B)}p_e\xrightarrow[\varepsilon\downarrow0]{}1,\qquad
 \limsup_{\varepsilon\downarrow0}\,
 \sup_{\mathcal I_\varepsilon(B)}\frac1n\log\sigma_e(C_e)\le-2\delta .
\end{equation}
For either rule, $Q_e(\tau<\infty)=1$ for each finite system
with $p_e>0$. The two orders of limits give
\begin{equation}\label{eq:limits}
 \boxed{\begin{aligned}
 \lim_{T\to\infty}\lim_{\varepsilon\downarrow0}\,
 \sup_{(n,e)\in\mathcal I_\varepsilon(B)} F_{\varepsilon,n,e}(T)&=0,\\
 \lim_{\varepsilon\downarrow0}\lim_{T\to\infty}\,
 \inf_{(n,e)\in\mathcal I_\varepsilon(B)} F_{\varepsilon,n,e}(T)&=1 .
 \end{aligned}}
\end{equation}
More precisely, for every fixed $\xi>0$,
\begin{equation}\label{eq:window}
 \inf_{\mathcal I_\varepsilon(B)}
 Q_e\!\left(T_\varepsilon<\tau^{\rm c}\le\tau^\Delta
                   \le h\exp\{n(D_0+\xi)\}\right)\xrightarrow[\varepsilon\downarrow0]{}1 .
\end{equation}
One choice of the sets $\mathcal S_\varepsilon$ works for all
$B$, neighbourhoods and observation rules in the theorem.
\end{theorem}

Along any choice of pairs $(n,e)\in\mathcal I_\varepsilon(B)$,
taking $\varepsilon\downarrow0$ first gives zero for each fixed $T$,
whereas taking $T\to\infty$ first gives one for each sufficiently small
$\varepsilon$. With $P_e$-probability tending to one as $\varepsilon\downarrow0$,
the trajectory starts in $C_e$, avoids it throughout
$[t_*,T_\varepsilon]$ and visits it infinitely often at the sampling
times. The neighbourhoods in the theorem form a neighbourhood base at
$g_0(v)\dd v$, since any weakly open neighbourhood can be intersected
with $\mathcal U_*$. The selection does not guarantee inclusion of an
arbitrary particle sequence satisfying \eqref{eq:scaling}.

\paragraph{Reconstruction from the kinetic profile.}
Write $P_{e,t}=(\Phi^t)_\#P_e$ and $Q_{e,t}=(\Phi^t)_\#Q_e$.
Reconstruct the ensemble at time $t$ by replacing $g_0$ with $g_t$
in the preparation \eqref{eq:prepared}. Thus, for $n\ge2$,
\begin{equation}\label{eq:reconstruction}
 \frac{\dd R_{e,t}}{\dd\sigma_e}(\omega)
   =\frac{\prod_{i=1}^n g_t(v_i)}
          {\int\prod_{i=1}^n g_t(V_i)\dd\sigma_e}.
\end{equation}
For $n\ge2$ each individual velocity under $\sigma_e$ has a
Lebesgue density, as the polar decomposition in
Section~\ref{sec:meaning} shows. Hence changing $g_t$ on a Lebesgue
null set leaves \eqref{eq:reconstruction} unchanged. The same section
proves that the denominator is finite and strictly positive for every
$e>0$. In particular $R_{e,0}=P_e$. Both $Q_{e,t}$ and $R_{e,t}$
enforce the same energy and exclusion constraints.
For $1\le k\le n$, the joint law of the first $k$ labelled particles
under $\rho$ is $\rho^{(k)}=(\operatorname{pr}_1,\ldots,\operatorname{pr}_k)_\#\rho\in\mathcal P(E^k)$.

\begin{theorem}[Information lost in kinetic reconstruction]\label{thm:info}
One can choose the sets $\mathcal S_\varepsilon$ in Theorem~\ref{thm:main}
so that the following also holds for every admissible $B$ and $\mathcal U$.
For each fixed integer $k\ge1$, $0\le T<\infty$ and bounded Lipschitz
$\Psi$ on $E^k$,
\begin{equation}\label{eq:marginal}
 \begin{aligned}
 \sup_{(n,e)\in\mathcal I_\varepsilon(B)}\ \sup_{0\le t\le T}
 \left|P_{e,t}^{(k)}(\Psi)-\mu_t^{\otimes k}(\Psi)\right|&\xrightarrow[\varepsilon\downarrow0]{}0,\\
 \sup_{(n,e)\in\mathcal I_\varepsilon(B)}\ \sup_{0\le t\le T}
 \left|Q_{e,t}^{(k)}(\Psi)-\mu_t^{\otimes k}(\Psi)\right|&\xrightarrow[\varepsilon\downarrow0]{}0 .
 \end{aligned}
\end{equation}
At fixed $t\ge0$, $R_{e,t}^{(k)}$ converges weakly to $\mu_t^{\otimes k}$
as $\varepsilon\downarrow0$, uniformly over $\mathcal I_\varepsilon(B)$.
For the full laws at this time we have
\begin{equation}\label{eq:loss}
 \boxed{\displaystyle
 \sup_{(n,e)\in\mathcal I_\varepsilon(B)}
 \left|\frac1n D(Q_{e,t}\Vert R_{e,t})
           -\big[\mathcal H(g_0)-\mathcal H(g_t)\big]\right|
 \xrightarrow[\varepsilon\downarrow0]{}0 .}
\end{equation}
At each fixed $t$ we also have, uniformly over $\mathcal I_\varepsilon(B)$,
\begin{equation}\label{eq:distinguish}
 \begin{aligned}
 \frac1n D(R_{e,t}\Vert P_e)&\xrightarrow[\varepsilon\downarrow0]{} D(g_t\Vert g_0),\\
 \frac1n D(Q_{e,t}\Vert P_e)&\xrightarrow[\varepsilon\downarrow0]{} D(g_t\Vert g_0)
                           +\mathcal H(g_0)-\mathcal H(g_t).
 \end{aligned}
\end{equation}
\end{theorem}

For each fixed $t\ge t_*$, \eqref{eq:loss} shows that
$n^{-1}D(Q_{e,t}\Vert R_{e,t})$ converges as $\varepsilon\downarrow0$
to the positive entropy gain $\mathcal H(g_0)-\mathcal H(g_t)$.
This discrepancy is invisible in the weak limit of each fixed marginal.
Corollary~\ref{cor:tv} shows that the full laws separate in total
variation, even though the reconstruction retains the correlations
imposed by the exact energy and spatial exclusion.

\paragraph{Structure of the proof.}
Sections~\ref{sec:abstract}--\ref{sec:shell} construct the observable,
compare the two probabilities of the initial macrostate and prove
recurrence with an upper bound on the waiting time.
Section~\ref{sec:continuous} transfers concentration from the
grand-canonical law to trajectories on each selected shell.
Section~\ref{sec:comparison} uses this estimate to prove both
theorems. Section~\ref{sec:discussion} considers joint limits of
particle number and observation time.

\section{Entropy dissipation and the choice of observable}\label{sec:abstract}
\subsection{The initial density along a trajectory}
The density $L_e$ in \eqref{eq:prepared} has two separate uses.
At the initial configuration it determines the probability assigned
to a trajectory. Evaluated at a later configuration, the same
function measures the relative weight that the preparation assigns
to the velocities then present. Write $\mathcal N_e=\int G_n\dd\sigma_e$.
With $\ell$ as in Section~\ref{sec:main}, conservation of $H_n$ gives
\begin{equation}\label{eq:likelihood}
 A_\ell(t):=\frac1n\sum_{i=1}^n\ell(V_i(\Phi^t\omega))
   =\frac1n\log L_e(\Phi^t\omega)+\frac{\log\mathcal N_e+\beta e}{n}.
\end{equation}
Thus $A_\ell(t)-A_\ell(0)$ is precisely the change in the logarithm
of the preparation density per particle, evaluated along the
trajectory. The term $\beta k$ contributes a constant on the shell.
The freedom to choose $\beta>0$ will allow us to truncate $\ell$
while retaining an integrable exponential weight.

Consider the contribution of a single elastic collision
$(v,w)\mapsto(v',w')$. The corresponding increment of $nA_\ell$ is
\begin{equation}\label{eq:collision}
 \log\frac{g_0(v')g_0(w')}{g_0(v)g_0(w)} .
\end{equation}
Write $F=g_0(v)g_0(w)$ and $F'=g_0(v')g_0(w')$.
At time zero the Boltzmann collision integral assigns the product
weight $F$ to the incoming pair. The involution
$(v,w,\widehat r)\mapsto(v',w',-\widehat r)$ preserves
$c_+\dd\widehat r\dd w\dd v$, since $(v'-w')\cdot(-\widehat r)=c$
and the reflection has unit absolute Jacobian. It reverses the sign
of \eqref{eq:collision}. Pairing the two contributions gives
\[
 F\log(F'/F)+F'\log(F/F')=(F-F')\log(F'/F)\le0 .
\]
The reflection gives the antisymmetry of the increment. The sign
comes from the product weights in the kinetic equation. Justifying
these weights from the dynamics requires control of incoming pairs at
contact \cite{DHMfull,DHM}. Here we use the resulting grand-canonical
estimates for bulk correlations \cite[Theorem~1]{DHM}. No convergence
of contact traces on the prescribed energy shells is required.

At positive times the Boltzmann operator weights incoming pairs
according to $g_t$, whereas the observable $\ell$ remains defined
by $g_0$. Thus the sign calculation at time zero does not establish
monotonicity of $m_\ell(t)=\int\ell g_t\dd v$. There is, however, an
exact comparison with the initial mean. Conservation of energy gives
\begin{equation}\label{eq:identity}
 m_\ell(0)-m_\ell(t)
  =\mathcal H(g_0)-\mathcal H(g_t)+D(g_t\Vert g_0).
\end{equation}
Indeed, the energy terms cancel, and
$\int g_t\log g_0\dd v=\mathcal H(g_t)-D(g_t\Vert g_0)$.
All quantities are finite. The Hessian assumption implies
\[
 \log g_0(v)\ge\log g_0(0)+\nabla\log g_0(0)\cdot v-K_0 k(v),
\]
which, together with the Gaussian upper bound, yields
$|\ell(v)|\le C_\beta(1+|v|^2)$. By nonnegativity of relative
entropy, the left side of \eqref{eq:identity} is bounded below by
$\mathcal H(g_0)-\mathcal H(g_{t_*})>0$ for every $t\ge t_*$.
This uniform separation is the only consequence of the $H$-theorem
needed for the return argument.

\subsection{A bounded observable separating the macrostates}
The function $\ell$ can grow quadratically, whereas the microscopic
concentration estimates below are formulated for bounded Lipschitz
tests. We require one truncation that works for all $t\ge t_*$.
The Gibbs variational inequality \cite[Lemma~6.2.13]{DZ}
allows us to choose the truncation
at the initial profile alone. The same inequality supplies the
exponential moment used to estimate the microcanonical measure
of the initial macrostate in Section~\ref{sec:weights}.

\begin{lemma}[A single separating observable]\label{lem:sep}
Under (K1)--(K4) the choice in Section~\ref{sec:main} yields a compactly
supported Lipschitz $\phi$ and $\delta>0$ for every sufficiently
large $R$. They satisfy $m(t)\le m(0)-3\delta$ for every $t\ge t_*$.
\end{lemma}
\begin{proof}
The Gibbs variational inequality at mean energy $\bar e$ reads
\[
 \int\phi g\dd v-\log Z_\phi-\beta\bar e\le \mathcal H(g).
\]
Indeed the difference is the nonnegative relative entropy of $g$
with respect to the normalized density $\exp(\phi-\beta k)/Z_\phi$.
At $g_0$ the bound can be approached by
$\phi_R=\chi_R\ell$, where $\chi_R$ is smooth, compactly
supported, between zero and one and equal to one on the ball of radius
$R$. These tests are Lipschitz by positivity and smoothness.
Dominated convergence applies since $g_0(|\log g_0|+\beta k)$ is
integrable and $\exp(\phi_R-\beta k)\le g_0+\exp(-\beta k)$.
As $R\to\infty$, $Z_{\phi_R}\to1$ and the left side tends to $\mathcal H(g_0)$.
By (K4) this gives the desired choice of $R$. Applying the same
inequality at $g_t$ and using monotonicity proves the uniform separation.
\end{proof}

\subsection{A criterion for sampled returns}
The separation in Lemma~\ref{lem:sep} implies that a visit to $C_e$
at a time $t\ge t_*$ requires $|Z(t)-m(t)|>2\delta$. For sampled
observations, the event of at least one such visit is a finite
union of inverse images at every finite $T$. More explicitly, for
$p_e>0$ we have
\begin{equation}\label{eq:record}
 Q_e(\tau^\Delta\le T)
   =\frac{1}{p_e}\int_{C_e}
       \mathbf1_{\{\exists\,j_*\le j\le\lfloor T/\Delta\rfloor:
                     \ \Phi^{j\Delta}\omega\in C_e\}}
       L_e(\omega)\dd\sigma_e(\omega).
\end{equation}
Formula~\eqref{eq:record} expresses the return probability as an
integral over initial configurations. The density $L_e$ is evaluated
at $\omega$, while each observation tests membership of the evolved
configuration in the same set $C_e$. Multiple visits along one
trajectory contribute only once. In particular, this probability
is distinct from the probability of occupying $C_e$ at a prescribed
final time. The following criterion states the precise hypotheses
under which recurrence and concentration yield different iterated
limits for this event.

\begin{lemma}[Sampled return criterion]\label{lem:return}
Fix $\Delta>0$ and an integer $j_*\ge1$. For each $\eta>0$ let
$S_\eta$ be a measurable self-map of a measurable space with
reference measure $\sigma_\eta$. Assume recurrence for $\sigma_\eta$.
Thus almost every point of each given measurable set revisits it
infinitely often. Let $P_\eta\ll\sigma_\eta$ be a probability law
and $Y_\eta$ a measurable real observable. For each fixed integer $j\ge0$, suppose
$Y_\eta\circ S_\eta^j\to m(j\Delta)$ in $P_\eta$-probability
as $\eta\downarrow0$, where $m(j\Delta)\le m(0)-3\delta$
for all $j\ge j_*$ and some $\delta>0$.
Let $A_\eta\subseteq\{|Y_\eta-m(0)|<\delta\}$ be measurable with
$P_\eta(A_\eta)\to1$ as $\eta\downarrow0$. Put $Q_\eta=P_\eta(\cdot\mid A_\eta)$ when
defined. Let $\tau_\eta=\Delta\inf\{j\ge j_*:S_\eta^j\omega\in A_\eta\}$
with integer $j$ and $\inf\varnothing=\infty$. For each such $\eta$,
$\tau_\eta$ is finite $Q_\eta$-almost surely. For each fixed finite
$T$, the probability of a return by $T$ tends to zero as $\eta\downarrow0$.
Consequently,
\[
 \lim_{T\to\infty}\lim_{\eta\downarrow0}Q_\eta(\tau_\eta\le T)=0,
 \qquad
 \lim_{\eta\downarrow0}\lim_{T\to\infty}Q_\eta(\tau_\eta\le T)=1 .
\]
\end{lemma}
\begin{proof}
For $A_\eta=\{|Y_\eta-m(0)|<\delta\}$, concentration at $j=0$ already guarantees
$P_\eta(A_\eta)\to1$ as $\eta\downarrow0$. The event of no
visit after the delay is a countable intersection of measurable
preimages. Its intersection with $A_\eta$ is $\sigma_\eta$-null by
recurrence and therefore $P_\eta$-null. Conditioning proves eventual
return. A visit at index $j\ge j_*$ requires a deviation exceeding
$2\delta$ from $m(j\Delta)$. The probability of a visit by $T$ is at most
\[
 \frac{1}{P_\eta(A_\eta)}
 \sum_{j=j_*}^{\lfloor T/\Delta\rfloor}
 P_\eta\big(|Y_\eta\circ S_\eta^j-m(j\Delta)|>2\delta\big)\xrightarrow[\eta\downarrow0]{}0
\]
by the finite union bound, with an empty sum understood as zero.
For each fixed $\eta$ with $Q_\eta$ defined, the same return probability
increases to one as $T\to\infty$ by eventual return. This gives both
iterated limits.
\end{proof}

In our application $S_\eta=\Phi^\Delta$, $Y_\eta=Z(0,\cdot)$ and
$A_\eta=C_e$ with $\eta=\varepsilon$. The hypotheses of Lemma~\ref{lem:return}
concern two different measures. Recurrence will be established under
$\sigma_e$, whereas concentration must hold under $P_e$. We first
quantify their relation on the particular set $C_e$ that enters
\eqref{eq:record}.

\section{The initial macrostate under the two measures}\label{sec:weights}
In this section the limit is $n\to\infty$. The estimates are uniform
over $|e-n\bar e|\le B\sqrt n$ for fixed $B$. They involve only
velocities, so they apply to every admissible count. Under $P_e$ the empirical law
concentrates at $g_0(v)\dd v$, while $\sigma_e(C_e)$ is exponentially
small. We first analyse the energy constraint and then estimate
the volume of the macrostate.

\subsection{Conditioning on the total energy}

Write $\dd S_r$ for surface area on the velocity sphere of radius
$\sqrt{2r}$. Define
\begin{equation}\label{eq:area}
 A_n(r)=\frac{1}{\sqrt{2r}}\int\dd S_r
       =\frac{(2\pi)^{dn/2}}{\Gamma(dn/2)}\,r^{\,dn/2-1},
 \qquad
 q_n(r)=\frac{1}{\sqrt{2r}}\int G_n\dd S_r .
\end{equation}
On the admissible domain, phase volume disintegrates as
$\mathcal Z_{\varepsilon,n} A_n(e)\dd e\,\dd\sigma_e$. In particular
\begin{equation}\label{eq:weight}
 L_e=\frac{A_n(e)}{q_n(e)}G_n,\qquad
 \frac1n\log A_n(e)=s(\bar e)+o(1)
\end{equation}
by Stirling's formula as $n\to\infty$, uniformly for the energies in \eqref{eq:scaling}.

In particular, $\mathcal N_e=q_n(e)/A_n(e)$. The function $q_n$ is the
density of the sum of $n$ independent copies of $k(V)$ for $V$
of density $g_0$. Set $q_n(r)=0$ for $r\le0$. The effect of fixing
the energy on any finite collection of velocities is determined
by the ratio of the density of the remaining energy to the density
of the total energy.

\begin{lemma}[Energy normalization and initial chaos]\label{lem:energy}
Fix $B$ and let $n\to\infty$. Uniformly for $|e-n\bar e|\le B\sqrt n$,
$c_B/\sqrt n\le q_n(e)\le C_B/\sqrt n$ for all large $n$ and every
fixed velocity marginal of $P_e$ converges in total variation to
the corresponding product of $g_0$. For each
$g_0$-integrable $\psi$ we have
\begin{equation}\label{eq:lln}
 \frac1n\sum_{i=1}^n\psi(v_i)
 \xrightarrow[n\to\infty]{}\int\psi g_0\dd v
 \quad\text{in }P_e\text{-probability}.
\end{equation}
\end{lemma}
\begin{proof}
The density of $k(V)$ is bounded by $C r^{d/2-1}\exp(-2ar)$ on $r>0$.
For $d\ge2$ this density is bounded, and $k(V)$ has variance
$\gamma^2\in(0,\infty)$ and finite third absolute moment. Petrov's
density estimate \cite[Section~2, Theorem~3]{Petrov} applies with
a single summand in the bounded-density hypothesis. It gives
\[
 \gamma\sqrt n\,q_n(n\bar e+\gamma\sqrt n\,y)
   =(2\pi)^{-1/2}\exp(-y^2/2)+O\!\left(\frac{1}{\sqrt n(1+|y|^3)}\right)
\]
as $n\to\infty$, uniformly in $y$, using the continuous version at positive energies.
This proves the bounds and also $\sup_r q_n(r)\le C/\sqrt n$.

For $j$ fixed and $n$ large, integrate the remaining velocities
in polar coordinates. The density of the first $j$ velocities relative
to $g_0^{\otimes j}$ is
\[
 \frac{q_{n-j}(e-\sum_{i=1}^j k(v_i))}{q_n(e)} .
\]
The formula applies at each prescribed $e>0$ by the surface
representation. For fixed displayed velocities the standardized
arguments in the local limit estimate differ by $o(1)$ as $n\to\infty$, uniformly for
$|e-n\bar e|\le B\sqrt n$. The ratio tends to one and is bounded by a
constant depending on $B,j$. Dominated convergence gives the marginal
claim. For bounded $\psi$ expand the square in \eqref{eq:lln} and use
the first two marginals. For integrable $\psi$ first let $n\to\infty$
with $\psi$ truncated at a fixed level. Then send the level to infinity,
using the uniform bound for the first marginal to control the tails.
\end{proof}

Since $\mathcal U$ is weakly open and contains $g_0(v)\dd v$, there
are bounded continuous tests $f_1,\ldots,f_k$ and a tolerance $a'>0$
such that
\[
 \max_{i\le k}\left|\nu(f_i)-\int f_i g_0\dd v\right|<a'
       \quad\Longrightarrow\quad \nu\in\mathcal U .
\]
Applying \eqref{eq:lln} to these tests and taking a finite union
bound gives $p_e\to1$ as $n\to\infty$, uniformly over the energy window. Thus the
conditioning that defines the return experiment changes any
event probability by at most $1-p_e=o(1)$, since $P_e$ is the
mixture of its restrictions conditioned on $C_e$ and $C_e^c$ with
weights $p_e$ and $1-p_e$. Applying the same law of large numbers
to $\log g_0$ and to each component of $v$, and using
\eqref{eq:weight} and $\log q_n(e)=o(n)$, gives
\begin{equation}\label{eq:typical}
 \frac1n\log L_e\xrightarrow[n\to\infty]{}
 I=\mathcal H(g_0)+s(\bar e),\qquad J_n/n\xrightarrow[n\to\infty]{} u
 \quad\text{in }P_e\text{-probability}.
\end{equation}

The first limit controls the density needed to convert a volume
estimate into a probability estimate. The second identifies the
region of momentum space occupied by a typical initial configuration.
Both enter the return-time bound in Section~\ref{sec:upper}.

\subsection{Microcanonical measure of the initial macrostate}
The first limit in \eqref{eq:typical} holds in $P_e$-probability,
whereas an estimate of $\sigma_e(C_e)$ must account for all
configurations in $C_e$. We therefore estimate the exponential
moment of the bounded observable directly. Set
$w_\phi(v)=\exp(\phi(v)-\beta k(v))$. On $\Sigma_e$ the factor
$\exp(\beta H_n)$ is constant. Integrating the last velocity in polar
coordinates therefore gives
\[
 \int\exp(nZ(0))\dd\sigma_e
 \le \frac{\exp(\beta e)}{A_n(e)}\, C_\phi Z_\phi^{n-1},\qquad
 C_\phi=\sup_{r>0} A_1(r)\exp(\|\phi\|_\infty-\beta r)<\infty .
\]
Indeed the last velocity has residual energy
$r=e-\sum_{i<n}k(v_i)$ and the other $n-1$ factors $w_\phi$ can be
integrated over the whole space. The bound at $r=0$ uses $d\ge2$.
Since $\mathcal U\subseteq\mathcal U_*$, on $C_e$ we have $Z(0)>m(0)-\delta$. Hence Markov's inequality,
\eqref{eq:weight} and the choice of $\delta$ in Section~\ref{sec:main}
give, as $n\to\infty$ uniformly in the energy window,
\begin{equation}\label{eq:rarestate}
 \frac1n\log\sigma_e(C_e)
 \le -2\delta-\mathcal H(g_{t_*})-s(\bar e)+o(1)\le-2\delta+o(1).
\end{equation}
For the last inequality, recall from Section~\ref{sec:micro_init} that
\[
D(g_{t_*}\Vert M)
=\mathcal H(g_{t_*})+s(r_0)\geq 0.
\]
Since $s$ is increasing and $r_0\leq\bar e$, it follows that
$\mathcal H(g_{t_*})\geq-s(r_0)\geq-s(\bar e)$.
\paragraph{Absolute continuity and the kinetic limit.}
For every finite system the continuous density $L_e$ is strictly
positive on the compact velocity sphere. Hence $P_e$ and $\sigma_e$
have exactly the same null sets. As $n\to\infty$, $p_e\to1$ and $\sigma_e(C_e)\to0$ by
\eqref{eq:rarestate}. Hence their total variation distance tends to one.
With the supremum over measurable subsets of $\Sigma_e$,
\[
 1\ \ge\ \sup_A |P_e(A)-\sigma_e(A)|
    \ \ge\ P_e(C_e)-\sigma_e(C_e)\ \xrightarrow[n\to\infty]{}\ 1 .
\]
In particular, the family $P_e$ is not uniformly absolutely
continuous with respect to the corresponding family $\sigma_e$.
The distinction is essential. An exceptional set of exactly zero
surface measure has zero probability under every finite preparation.
A sequence of sets with vanishing surface measure can carry
asymptotically all of the initial probability.

\section{Recurrence at fixed particle number}\label{sec:shell}
Fix $n,\varepsilon$ and $e>0$. The preparation determines which
initial configurations are typical. The measure preserved by the
dynamics determines which trajectories are recurrent. We establish
invariance on the prescribed shell, transfer recurrence to the
conditioned initial law, and then use the geometry of the shell to
obtain an upper bound on the return time.

\subsection{Invariance at the prescribed energy}

On the torus the regular hard-sphere flow preserves phase volume
and kinetic energy \cite[Definition~1.1 and Proposition~1.2]{DHM}.
For the corresponding Euclidean result on exceptional configurations
see \cite[Proposition~4.1.1]{GST}. DHM use pre-impact velocities
at contact. We use post-impact velocities. At each fixed time the
preimage of the contact set has zero phase volume by invariance,
so the two representatives give the same fixed-time laws under
any preparation with a phase density.

Disintegrating phase volume at a fixed time gives invariance of
$\sigma_e$ for almost every energy. Theorem~\ref{thm:main} allows
the energy to be specified in advance, so we need invariance on
each positive energy shell. We first use local finiteness of
collisions and right continuity to establish invariance for all
times on one shell. A common rescaling of all velocities then
transports this conclusion to every other positive energy.

To justify right continuity, first restrict phase volume to
$0<H_n<E_0$ for fixed $E_0>0$. There, the volume of initial states
having a collision in $[0,b]$ is at most $C_{n,\varepsilon,E_0}b$.
Indeed the first colliding pair reaches contact by free flight.
At fixed velocities the initial displacement $x_j-x_i$ lies in the image of
$(t,\widehat r)\mapsto\varepsilon\widehat r+t(v_i-v_j)$ on the torus,
$0\le t\le b$, $\widehat r\in\mathbb S^{d-1}$. The area formula bounds
this volume by $C_d\varepsilon^{d-1}b|v_i-v_j|$. Sum over pairs and
integrate over the bounded velocity region. Invariance now bounds the
integral of the number of cells containing collisions in any dyadic
partition of $[0,T]$ by $C_{n,\varepsilon,E_0}T$. Every finite set of
distinct collision times lies in distinct cells once the mesh
$T2^{-m}$ is small enough. As $m\to\infty$, Fatou's lemma gives local finiteness almost everywhere, first at fixed $T,E_0$ and
then by countable exhaustion.

By uniqueness of disintegration, for each rational $t\ge0$ the flow
preserves $\sigma_e$ for almost every $e>0$. Choose a single $e_0>0$
for which all these identities and almost-sure regularity with locally
finite collisions hold. For each $t\ge0$ take rational $t_m\downarrow t$.
Right continuity and bounded convergence on continuous bounded tests
extend invariance to $t$ on this shell.
For $a>0$ write $D_a(x_{1:n},v_{1:n})=(x_{1:n},a v_{1:n})$. Free flight and
elastic reflection give
\begin{equation}\label{eq:speed}
 \Phi^t D_a=D_a\Phi^{at},\qquad
 (D_a)_\#\sigma_{e_0}=\sigma_{a^2e_0}.
\end{equation}
Scaling preserves regularity. Thus $\sigma_e$ is invariant and almost
every path is regular with locally finite collisions on \emph{every}
positive shell.

\subsection{Transfer of recurrence to the initial law}
Fix $\Delta>0$ and define the set of initial states in $C_e$ with
only finitely many sampled visits by
\[
 E_\Delta=C_e\setminus
      \limsup_{j\to\infty}(\Phi^{j\Delta})^{-1}C_e .
\]
Assume $p_e>0$. Then $\sigma_e(C_e)>0$ by $P_e\ll\sigma_e$.
The map $\Phi^\Delta$ preserves the finite measure $\sigma_e$,
so the measurable form of Poincar\'e's recurrence theorem
\cite[Theorem~1.2.1]{VO} gives $\sigma_e(E_\Delta)=0$.
No ergodicity assumption is needed. Absolute continuity yields
\[
 Q_e(E_\Delta)=\frac{1}{p_e}\int_{E_\Delta} L_e\dd\sigma_e=0 .
\]
This is the only change of measure needed for almost-sure recurrence.
It requires neither stationarity of $P_e$ nor a bound on $L_e$
uniform in the particle number. Removing the first $j_*-1$ sampling
times leaves infinitely many visits on the complement of
$E_\Delta$ in $C_e$. Consequently $\tau^{\rm c}\le\tau^\Delta<\infty$
holds $Q_e$-almost surely.

For continuous observation, $t\mapsto\widehat g_n(\Phi^t\omega)$ is right-continuous and
piecewise constant, with finitely many jumps on compact intervals
along regular trajectories. A finite first visit is therefore attained.
For $T\ge t_*$, a visit in $[t_*,T]$ can be detected at a rational time in $[t_*,T)$
or at $T$ itself, which proves measurability. For either observation
rule, continuity of probability under increasing unions gives
\[
 \lim_{T\to\infty} Q_e(\tau\le T)=Q_e(\tau<\infty)=1 .
\]
The return time in this statement depends on the initial configuration.
The argument provides no common time at which the evolved ensemble
must recover its initial distribution.

\subsection{Momentum conservation and the return-time bound}\label{sec:upper}
For a quantitative estimate, the size of the region accessible to
a prepared trajectory becomes relevant. The decomposition
\[
 H_n=\frac{|J_n|^2}{2n}
       +\frac12\sum_{i=1}^n\left|v_i-\frac{J_n}{n}\right|^2
\]
separates the energy of the centre of mass from the energy of
relative motion. Elastic collisions conserve $J_n$ and redistribute
energy among the relative velocities. By \eqref{eq:typical} the
second term divided by $n$ converges in $P_e$-probability to $r_0$
as $n\to\infty$ in the energy window.
We apply the disjointness argument underlying Poincar\'e's
volume estimate \cite[\S8, pp.~71--72]{Poincare1890} within an
invariant region of typical momenta. The reference measure remains $\sigma_e$ throughout.

\begin{proposition}[Waiting time on the shell]\label{prop:upper}
Along every sequence satisfying \eqref{eq:scaling} with $\xi,\Delta>0$ fixed,
\[
 Q_e\big(\tau^\Delta>h\exp\{n(D_0+\xi)\}\big)\xrightarrow[\varepsilon\downarrow0]{}0 .
\]
\end{proposition}
\begin{proof}
Let $A\subset\Sigma_e$ be invariant and
$W_l=C_e\cap\{\tau^\Delta>lh\}$ for an integer $l\ge1$.
The $l+1$ preimages of $W_l\cap A$ under $\Phi^{ih}$, $0\le i\le l$,
are disjoint. Indeed two memberships with indices $i<j$ would give
a visit after $(j-i)h$, an allowed sample no later than $lh$.
All preimages lie in $A$, so $\sigma_e(W_l\cap A)\le\sigma_e(A)/(l+1)$.
To pass from volume to probability, split $W_l$ according to whether
the initial configuration lies in $A$ and whether $L_e\le\exp(z)$.
On the intersection of these two sets the density is bounded by
$\exp(z)$. Consequently, for every real $z$,
\begin{equation}\label{eq:tail}
 p_e Q_e(\tau^\Delta>lh)\le P_e(A^c)+P_e(\log L_e>z)
              +\frac{\exp(z)\sigma_e(A)}{l+1}.
\end{equation}

We choose $A$ so that $P_e(A)\to1$ as $\varepsilon\downarrow0$ and
\[
 \frac1n\log\sigma_e(A)\le s(r_0)-s(\bar e)+\xi/3
\]
for all large $n$. For $u=0$ take the entire shell. Otherwise let
$w=u/|u|$, choose $0<\kappa<|u|$ and take the invariant cap
$A=\{w\cdot J_n/n\ge |u|-\kappa\}$. The first assertion follows from
\eqref{eq:typical}. Under $\sigma_e$, $w\cdot J_n/n$ has the law of
$\sqrt{2e/n}$ times the first coordinate of a uniform unit vector
in $\RR^{dn}$, by rotation to the axis $(w,\ldots,w)/\sqrt n$.
Slicing the unit sphere gives this coordinate density
$c_{dn}(1-y^2)^{(dn-3)/2}$ for $-1<y<1$, with
$c_m=\Gamma(m/2)/(\sqrt{\pi}\Gamma((m-1)/2))=O(\sqrt m)$ as $m\to\infty$.
For fixed $\kappa$ this gives
\[
 \limsup_{\varepsilon\downarrow0}\frac1n\log\sigma_e(A)
 \le\frac d2\log\!\left(1-\frac{(|u|-\kappa)^2}{2\bar e}\right).
\]
As $\kappa\downarrow0$ this upper bound tends to
$s(r_0)-s(\bar e)$. Fix $\kappa$ small enough for the stated bound.
Now set $z=n(I+\xi/3)$ and $l=\lfloor\exp(n(D_0+\xi))\rfloor$.
The first two terms of \eqref{eq:tail} vanish as $\varepsilon\downarrow0$ by \eqref{eq:typical}.
Since $I+s(r_0)-s(\bar e)=D_0$, the last is at most $\exp(-n\xi/3)$.
Since $p_e\to1$ as $\varepsilon\downarrow0$, this proves the claim.
\end{proof}

The initial density contributes the exponent $I$ in
\eqref{eq:typical}. Restriction to the invariant momentum region
subtracts $s(\bar e)-s(r_0)$, leaving $D_0=D(g_0\Vert M)$.
In thermodynamic units the entropy difference between the prepared
profile and equilibrium is
\[
 \Delta S_{\rm eq}=n\big(S_{\rm kin}(M)-S_{\rm kin}(g_0)\big)
                  =n k_{\rm B}D_0 .
\]
Thus the exponential factor in Proposition~\ref{prop:upper} has
Boltzmann's entropy--volume form $\exp(\Delta S_{\rm eq}/k_{\rm B})$
up to the slack $\exp(n\xi)$. It gives a one-sided bound in
probability. Volume preservation alone cannot predict how soon a
return occurs. To see this, consider the auxiliary flow that translates
all centres by $tJ_n/n$ and leaves the velocities fixed. For each
velocity configuration this common translation preserves all pairwise
distances and the uniform position law $X_{\varepsilon,n}$. It
therefore preserves $\sigma_e$, yet every empirical velocity average
remains constant.

\section{Kinetic concentration on a prescribed energy shell}\label{sec:continuous}
The proof of recurrence used invariance at finite size. We now
let the system grow and estimate the probability of an early return.
By Lemma~\ref{lem:sep} a visit to $C_e$ at $t\ge t_*$ requires
$|Z(t)-m(t)|>2\delta$. At finitely many sampling times it suffices
to bound each deviation separately. For continuous observation
we need control at a time that may depend on the trajectory.

\subsection{Concentration of empirical observables}
We formulate the estimate for general observables on one-particle
phase space. The velocity test $\psi(x,v)=\phi(v)$ will control the
return event. The larger class of tests will identify the limiting
empirical distribution and hence the fixed-particle marginals.

For a bounded Lipschitz test $\psi$ on $E$ write
\[
 Z_\psi(t,\omega)=\frac1n\sum_i\psi\big((\Phi^t\omega)_i\big),\qquad
 m^\psi(t)=\mu_t(\psi).
\]
\begin{proposition}[Concentration along the trajectory]\label{prop:path}
Under (K1)--(K4) there are sets $\mathcal S_\varepsilon$ satisfying
\eqref{eq:counts} such that for every fixed $0\le B<\infty$, bounded
Lipschitz $\psi$ and $\zeta>0$,
\begin{equation}\label{eq:path}
 \sup_{(n,e)\in\mathcal I_\varepsilon(B)}
 P_e\!\left(\sup_{0\le t\le T_\varepsilon}
       |Z_\psi(t)-m^\psi(t)|>\zeta\right)\xrightarrow[\varepsilon\downarrow0]{}0 .
\end{equation}
\end{proposition}

Two features of \eqref{eq:path} require additional arguments.
First, the collision expansion for independent initial velocities
averages over the total energy. Second, a mean-square bound uniform
in $t$ places the supremum over time outside the expectation.
In \eqref{eq:path} the supremum is taken along each trajectory
before the probability is evaluated. The scaling identity \eqref{eq:speed} links
these issues. A change of velocity scale moves the initial state to
a different energy shell and simultaneously changes the time at which
the original trajectory is evaluated.

\subsection{Selecting particle numbers from the grand-canonical law}\label{sec:selection}
For $n\ge1$ in the support of $\pi_\varepsilon$, let
\[
 \mathbb P^{[n]}=X_{\varepsilon,n}\otimes g_0^{\otimes n},
 \qquad \mathbb P=\mathbb P^{[n]}\quad\text{when $n$ is fixed}.
\]
The disintegration in \eqref{eq:weight} gives
$\mathbb P=\int_0^\infty P_r\,q_n(r)\dd r$. Thus $\mathbb P$
differs from $P_e$ only through the distribution of the total energy.

Take $\Delta_{\rm m}=T_\varepsilon^{-1}$,
$J=1+\lfloor T_\varepsilon/\Delta_{\rm m}\rfloor$ and
$t_j=j\Delta_{\rm m}$ for $0\le j<J$. For each member $\psi$ of
a countable family we seek a bound on the sum of the mean square
errors at the mesh points,
\begin{equation}\label{eq:mesh}
 \mathcal E_{n,\psi}:=\sum_{j=0}^{J-1}
 \EE_{\mathbb P^{[n]}}|Z_\psi(t_j)-\mu_{t_j}(\psi)|^2 .
\end{equation}
Let $\mathcal V_\varepsilon$ denote the torus volume of a radius-$\varepsilon$
ball. Under the grand-canonical law $\mathbb G_\varepsilon$ let $N$
have law $\pi_\varepsilon$ and, conditionally on $N=n$, take the initial
law $\mathbb P^{[n]}$, using the empty configuration at zero. Set
$Y_\psi(t)=\lambda^{-1}\sum_{i=1}^N\psi((\Phi^t\omega)_i)$ and
write $f_s(t)$ for the scaled factorial densities of
\cite[(1.13)]{DHM}. Separating equal and distinct labels gives
\[
 \EE_{\mathbb G_\varepsilon}Y_\psi(t)=\int\psi f_1(t),\qquad
 \EE_{\mathbb G_\varepsilon}Y_\psi(t)^2
  =\lambda^{-1}\int\psi^2 f_1(t)+\int(\psi\otimes\psi)f_2(t).
\]
Fix $0<2\beta_{\rm v}<a$. The Gaussian bound (K3) and $\nabla_x g_0=0$
give the bounds in \cite[(1.17)]{DHM} with a fixed constant $A$.
By conservation of energy in each collision, (K3) bounds both gain
and loss by $C'(1+|v|)e^{-a|v|^2}$. Taking differences in (K2) therefore
gives $\|e^{2\beta_{\rm v}|v|^2}(g_t-g_s)\|_\infty\le C''|t-s|$.
For fixed $\alpha$ and $A$, the ratio of the two sides of
\cite[(1.16)]{DHM} is $O((\log|\log\varepsilon|)^{-1/4})$ at
$t_{\rm fin}=T_\varepsilon$ as $\varepsilon\downarrow0$. Theorem~1 of \cite{DHM}, equation~(1.18),
then gives, for some $\theta=\theta(d)>0$,
\[
 \sup_{0\le t\le T_\varepsilon}
 \|f_s(t)-\mathbf1_{\mathcal D_s}\mu_t^{\otimes s}\|_{L^1}
 \le\varepsilon^\theta,\qquad s=1,2,
\]
where measures in this display denote their densities.
For $\|\psi\|_\infty\le1$ the first moment has error at most
$\varepsilon^\theta$ and the pair term differs from $\mu_t(\psi)^2$
by at most $\varepsilon^\theta+\mathcal V_\varepsilon$. The volume term
comes from the excluded pair of positions. The diagonal contribution
is bounded by $(1+\varepsilon^\theta)/\lambda$. Expanding the square gives
\begin{equation}\label{eq:L2}
 \sup_{0\le t\le T_\varepsilon}
 \EE_{\mathbb G_\varepsilon}|Y_\psi(t)-\mu_t(\psi)|^2
 \le r_\varepsilon:=(1+\varepsilon^\theta)/\lambda+
                     3\varepsilon^\theta+\mathcal V_\varepsilon .
\end{equation}
In particular $Y_1=N/\lambda$. At $N=0$ take $\mathbb P^{[0]}$
to be the point mass on the empty state and define $Z_\psi$ by
integrating against a fixed probability on $E$. Since
$|Z_\psi-Y_\psi|\le|1-N/\lambda|$ on every sector, the estimate
\eqref{eq:L2} for $\psi$ and $1$ bounds the mean square error
of $Z_\psi$ by $4r_\varepsilon$.

Choose a countable family $(\psi_l)_{l\ge1}$ of bounded Lipschitz
functions of sup norm at most one, dense in this class for uniform
convergence on compact sets. Such a family exists by separability
and metrizability of $C(E)$ with the compact-open topology.
On the support of $\pi_\varepsilon$ define
\[
 \mathcal F_\varepsilon(n)=(n/\lambda-1)^2+
 \sum_{l\ge1}2^{-l}\mathcal E_{n,\psi_l} .
\]
By Tonelli's theorem,
\[
 \sum_n\pi_\varepsilon(n)\mathcal F_\varepsilon(n)
 \le\mathcal R_\varepsilon:=(1+4J)r_\varepsilon=o(1),
\]
as $\varepsilon\downarrow0$, since $J=O(T_\varepsilon^2)$ and
$r_\varepsilon$ decays at least as a positive power of $\varepsilon$. Markov's inequality gives
\[
 \mathcal S_\varepsilon=
 \{n:\pi_\varepsilon(n)>0,\ \mathcal F_\varepsilon(n)\le\sqrt{\mathcal R_\varepsilon}\},
 \qquad
 \pi_\varepsilon(\mathcal S_\varepsilon)\ge1-\sqrt{\mathcal R_\varepsilon}.
\]
For $n\in\mathcal S_\varepsilon$,
\begin{equation}\label{eq:selected}
 |n/\lambda-1|\le\mathcal R_\varepsilon^{1/4},\qquad
 \mathcal E_{n,\psi_l}\le 2^l\sqrt{\mathcal R_\varepsilon}
       \xrightarrow[\varepsilon\downarrow0]{}0\quad\text{for each fixed }l .
\end{equation}
This proves \eqref{eq:counts} and excludes $0$ and $1$ for small
$\varepsilon$. One set $\mathcal S_\varepsilon$ works for each
fixed $l$, independently of the energy and the return event.
After passage to the shell, conservation of energy controls the
velocity tails, so approximation by a single fixed $\psi_l$ at each
tolerance suffices.

\subsection{Comparison of neighbouring energy shells}\label{sec:transfer}
Since the auxiliary energy law has density $q_n$, a bound on its
average gives no direct control at a specified value $e$. We compare
a subset of $\Sigma_e$ with its radial extension to neighbouring
shells. A relative change of velocity of order $n^{-1/2}$ induces
an energy change of order at most $\sqrt n$, precisely the scale
on which Lemma~\ref{lem:energy} bounds the energy density from below.
For measurable $A\subset\Sigma_e$ define
\[
 \mathcal T_e(A)=\{D_a\omega:\omega\in A,\ |a-1|\le n^{-1/2}\}.
\]
For $n>1$ the radial coordinates are unique on this set, which is
measurable by the inverse radial map.

\begin{lemma}[Radial comparison]\label{lem:tube}
For fixed $B$ and all sufficiently large $n$, there is a common
$C_B<\infty$ such that $P_e(A)\le C_B\mathbb P(\mathcal T_e(A))$
for every such $A$ and every $|e-n\bar e|\le B\sqrt n$.
\end{lemma}
\begin{proof}
For $\omega\in A$ write $F_\omega(a)=(dn-1)\log a+\log G_n(a v_{1:n})-\log G_n(v_{1:n})$.
Polar integration at radius $a\sqrt{2e}$ and \eqref{eq:weight} give
\[
 \mathbb P(\mathcal T_e(A))
 =2e\,q_n(e)\int_A\int_{1-n^{-1/2}}^{1+n^{-1/2}}
              \exp(F_\omega(a))\dd a\,\dd P_e(\omega) .
\]
On $[1/2,3/2]$, $F_\omega(1)=0$ and
$F_\omega''(a)\ge-4(dn-1)-2K_0e\ge-Cn$.
On the half interval where $F_\omega'(1)(a-1)\ge0$, Taylor's
inequality gives $F_\omega(a)\ge-C/2$. The inner integral is at
least $\exp(-C/2)/\sqrt n$. Since $e/n\to\bar e>0$ uniformly as $n\to\infty$,
Lemma~\ref{lem:energy} gives the result.
\end{proof}

The uniform constant in Lemma~\ref{lem:tube} results from the
balance between the radial width $n^{-1/2}$ and the factor
$2e\,q_n(e)$ of order $\sqrt n$. The one-sided Taylor estimate
avoids any uniform smallness assumption on $F'_\omega(1)$, which
can depend strongly on the configuration.

It remains to compare observables along the two trajectories. By
\eqref{eq:speed}, an observation at time $t$ of the rescaled system
corresponds to an observation at time $at$ of the original system,
followed by multiplication of the velocities by $a$. The time shift
is at most $T_\varepsilon/\sqrt n$. Even an arbitrarily small shift
may straddle an impact and hence produce a finite change in an
individual velocity.

\subsection{Control of the empirical average between observations}
For $s\ge0$ and $b>0$ let $N_{\rm hit}(s,b)$ denote the number
of distinct labels participating in at least one collision during
$[s,s+b]$. For any regular trajectory in $\Sigma_e$ and any $s<t$,
\[
 |Z_\psi(t)-Z_\psi(s)|
 \le 2\|\psi\|_\infty\,\frac{N_{\rm hit}(s,t-s)}{n}
     +\operatorname{Lip}_x(\psi)(t-s)\sqrt{2e/n} .
\]
Here $\operatorname{Lip}_x$ denotes the Lipschitz constant in
position, uniform in velocity. Each participating label contributes
at most $2\|\psi\|_\infty/n$ to the difference, regardless of its
number of collisions. The remaining particles move freely, so
Cauchy--Schwarz and $H_n=e$ give the second term. For the velocity
test $\phi$ defining the outer neighbourhood $\mathcal U_*$, this term vanishes identically.
A macroscopic change over a short time interval therefore requires
the participation of a positive fraction of all particles.

\begin{lemma}[Short-interval estimate]\label{lem:labels}
For each $0<\varpi<1$ there are $b_0,c>0$ such that, for all $t\ge0$,
$0<b\le b_0$ and sufficiently small $\varepsilon$,
\[
 P_e\big(N_{\rm hit}(t,b)\ge\varpi n\big)\le\exp(-cn)
\]
uniformly for $(n,e)\in\mathcal I_\varepsilon(B)$ at fixed $B$.
\end{lemma}

The same estimate controls both the time shift in the radial
comparison and possible visits between consecutive mesh points.
We include the proof since the number of collisions of a single
particle need not be bounded uniformly in the system size.

\begin{proof}
By boundedness of $g_0$, \eqref{eq:weight} and Lemma~\ref{lem:energy}
we have $L_e\le C^n$. Invariance of $\sigma_e$ therefore bounds the
left side by $C^n\sigma_e(N_{\rm hit}(0,b)\ge\varpi n)$.

We bound this surface integral by extending the velocities radially
over $e\le H_n\le 2e$. By \eqref{eq:speed}, increasing the speed
along any ray increases the time observed from zero. Thus the fraction
of directions with at least $\varpi n$ colliding labels cannot decrease
as the radius increases. The annulus has velocity volume
$\int_e^{2e} A_n(r)\dd r\ge e A_n(e)\ge C^{-n}$ by \eqref{eq:weight},
and $\exp(-H_n)\ge\exp(-2e)$ there. Since $e=O(n)$ uniformly as $n\to\infty$, we obtain
\[
 \sigma_e(N_{\rm hit}(0,b)\ge\varpi n)
 \le\frac{C^n}{\mathcal Z_{\varepsilon,n}}
 \int_{\mathcal D_n\times\RR^{dn}}
 \mathbf1_{\{N_{\rm hit}(0,b)\ge\varpi n\}}
             \exp(-H_n)\dd x_{1:n}\dd v_{1:n} .
\]
This integral factors over disjoint groups of labels once the
constraints between groups are dropped. For $m\ge2$ labels evolving
in isolation, Bodineau, Gallagher, Saint-Raymond and Simonella
\cite[Definition~II.1, (37)]{BGSScluster} bound the integral of the
connected collision graph event on $[0,b]$ with weight $\exp(-H_m)$ by
$m!C^m(\varepsilon^{d-1}b)^{m-1}$. This estimate allows repeated
collisions. In their notation the activity is $\varepsilon^{-(d-1)}$.
Taking $\beta=4$ in their Maxwellian $M_{\beta/4}$ gives exponent
$-k(v)$, with the normalization absorbed into $C^m$.

If exactly $k$ labels collide, the nontrivial connected components have
sizes $m_1,\ldots,m_j\ge2$ with sum $k$. Each component follows its
isolated motion. Drop restrictions between components and on the other
labels. For fixed ordered sizes there are $\binom nk k!/\prod_i m_i!$
assignments. Summing over ordered sizes counts each partition $j!$
times, even when sizes repeat, since the blocks have distinct labels.
There are at most $2^k$ compositions, and each unused label contributes
at most $(2\pi)^{d/2}$. The integral is bounded by
\[
 C_0^n\sum_{k=\lceil\varpi n\rceil}^{n}\ \sum_{1\le j\le k/2}
 \binom nk \frac{k!}{j!}(2C)^k(\varepsilon^{d-1}b)^{k-j}
 \le C_1^n b^{\varpi n/2}.
\]
Indeed,
\[
 \binom nk\frac{k!}{j!}(\varepsilon^{d-1}b)^{k-j}
 \le \frac{n^j}{j!}(n\varepsilon^{d-1})^{k-j}b^{k-j}.
\]
Here $n\varepsilon^{d-1}$ stays bounded, $k-j\ge k/2\ge\varpi n/2$,
$b\le1$ and $\sum_j n^j/j!\le\exp(n)$.
Successive insertion gives
$\mathcal Z_{\varepsilon,n}\ge(1-n\mathcal V_\varepsilon)^n$ with
$n\mathcal V_\varepsilon=O(\varepsilon)$ as $\varepsilon\downarrow0$. Choosing $b_0$ small absorbs all
the exponential factors.
\end{proof}

\subsection{From observations on the mesh to the whole trajectory}
\begin{proof}[Proof of Proposition~\ref{prop:path}]
First take $\psi=\psi_l$ with $l$ fixed and put $K_\psi=\|\psi\|_\infty$.
The function $m^\psi$ is Lipschitz in time by (K2). Indeed
$\|Q(g_t,g_t)\|_1$ is bounded by a dimensional constant times
$\iint|v-w|g_t(v)g_t(w)\dd v\dd w$, uniformly bounded by energy
conservation.

Use the mesh of \eqref{eq:mesh}. Fix $\varpi>0$ sufficiently small,
then take $\varepsilon$ small enough that $2\Delta_{\rm m}\le b_0$ and
\[
 2K_\psi\varpi+\operatorname{Lip}(\psi)\Delta_{\rm m}\sqrt{2e/n}<\zeta/4 .
\]
The variation of $m^\psi$ over intervals of length $\Delta_{\rm m}$
is then less than $\zeta/4$. By Lemma~\ref{lem:labels}, except on a set
of $P_e$-probability at most
$(1+T_\varepsilon/\Delta_{\rm m})\exp(-cn)$, each interval
$[(t_j-\Delta_{\rm m})_+,t_j+\Delta_{\rm m}]$ has fewer than $\varpi n$ colliding labels.
These intervals cover $[0,T_\varepsilon]$, including the last partial
mesh interval. On each of them the bound on the change of $Z_\psi$
gives $|Z_\psi(t)-Z_\psi(t_j)|<\zeta/4$.

Let $A$ be the set of remaining shell points where the supremum in
\eqref{eq:path} exceeds $\zeta$. At some mesh point the deviation exceeds
$\zeta/2$. For any $|a-1|\le n^{-1/2}$,
$|at_j-t_j|\le T_\varepsilon/\sqrt n<\Delta_{\rm m}$ for large $n$, since
$T_\varepsilon^2=o(\sqrt n)$ uniformly as $\varepsilon\downarrow0$ by \eqref{eq:selected}. The scaling
identity \eqref{eq:speed} gives
\[
 |Z_\psi(t_j,D_a\omega)-Z_\psi(at_j,\omega)|
 \le\operatorname{Lip}(\psi)|a-1|\sqrt{2e/n}<\zeta/8 .
\]
Thus every point of $\mathcal T_e(A)$ has a deviation exceeding
$\zeta/2-\zeta/4-\zeta/8=\zeta/8$ at some mesh point $t_j$. Even if $at_j>T_\varepsilon$,
only Lemma~\ref{lem:labels} and the mechanical comparison are used
at the shifted time. The kinetic estimate applies at $t_j$.
Thus Lemma~\ref{lem:tube}, a union bound over the mesh and
Chebyshev's inequality give
\[
 P_e(A)\le 64 C_B\,\mathcal E_{n,\psi}/\zeta^2 .
\]
Right continuity ensures measurability of the suprema.
As $\varepsilon\downarrow0$, both the right-hand side and $J\exp(-cn)$
tend to zero uniformly by \eqref{eq:selected}. This proves \eqref{eq:path} for each $\psi_l$.

For a general test, normalize $\|\psi\|_\infty\le1$.
Outside $\TT^d\times\{|v|\le R\}$ the empirical and kinetic laws
have masses at most $2e/(nR^2)$ and $2\bar e/R^2$ at every time.
Choose $R$ large and then approximate $\psi$ on this compact set
by one $\psi_l$. The resulting error in the difference of the two
averages is at most twice the uniform approximation error plus
$4(e/n+\bar e)/R^2$, hence less than $\zeta/2$ uniformly for all
large $n$. With $R$ and $l$ now fixed, let $\varepsilon\downarrow0$
in the estimate for $\psi_l$ at tolerance $\zeta/2$.
\end{proof}

\section{Macroscopic returns and microscopic information}\label{sec:comparison}
\subsection{Proof of Theorem~\ref{thm:main}}
\begin{proof}
Choose $\mathcal S_\varepsilon$ as in Proposition~\ref{prop:path}.
By \eqref{eq:counts} every choice of pairs from $\mathcal I_\varepsilon(B)$
satisfies \eqref{eq:scaling}. Lemma~\ref{lem:energy} and
\eqref{eq:rarestate} give \eqref{eq:two} uniformly on these pairs.
In particular $p_e\ge1/2$ for all sufficiently small $\varepsilon$.

\emph{Kinetic limit first.}
For sampled observations, Lemma~\ref{lem:return} applies to
\eqref{eq:record} by Lemma~\ref{lem:sep}, Proposition~\ref{prop:path}
and the recurrence proved in Section~\ref{sec:shell}. To obtain
the uniform bound for both observation rules, note that a visit
during $[t_*,T_\varepsilon]$ forces $|Z(t)-m(t)|>2\delta$ at some
time in this interval. Consequently
\[
 Q_e(\tau^\Delta\le T_\varepsilon)
 \le Q_e(\tau^{\rm c}\le T_\varepsilon)
 \le \frac{1}{p_e}\,
 P_e\!\left(\sup_{0\le t\le T_\varepsilon}|Z(t)-m(t)|>2\delta\right).
\]
The supremum of the right-hand side over $\mathcal I_\varepsilon(B)$
tends to zero as $\varepsilon\downarrow0$ by \eqref{eq:path} with $\psi(x,v)=\phi(v)$.
Since $T_\varepsilon$ eventually exceeds each fixed $T$, the inner
limit in the first line of \eqref{eq:limits} is zero for every such $T$.
It remains zero as $T\to\infty$. Combining the estimate through
$T_\varepsilon$ with Proposition~\ref{prop:upper} gives \eqref{eq:window}. Indeed a
failure of uniformity in that upper bound would produce a sequence
in \eqref{eq:scaling} contradicting the proposition.

\emph{Observation time first.}
At each finite size, Section~\ref{sec:shell} gives eventual return
with $Q_e$-probability one whenever $p_e>0$.
To pass to the infimum in the second line of \eqref{eq:limits}
we also need uniformity as $T\to\infty$ at \emph{fixed} sufficiently
small $\varepsilon$. Take
$A=\Sigma_e$ and $z=\log\|L_e\|_\infty$ in \eqref{eq:tail}.
Since every multiple of $h$ is an allowed sample after the delay,
for $T\ge h$ and either rule we have
\[
 \sup_{\mathcal I_\varepsilon(B)}Q_e(\tau>T)
 \le \frac{1}{1+\lfloor T/h\rfloor}
     \sup_{\mathcal I_\varepsilon(B)}\frac{\|L_e\|_\infty}{p_e}.
\]
Indeed $\tau^{\rm c}\le\tau^\Delta$. The last supremum is finite.
We have $p_e\ge1/2$ uniformly for small $\varepsilon$, and packing
permits only finitely many counts at fixed diameter. For each of
them the allowed velocities lie in a compact ball on which $g_0$
has positive minimum and finite maximum. Their ratio raised to
the power $n$ bounds $L_e$ by \eqref{eq:prepared}. Thus the infimum of the return probabilities
tends to one as $T\to\infty$ at each sufficiently small fixed $\varepsilon$.
Letting $\varepsilon\downarrow0$ gives the second line of \eqref{eq:limits}.
\end{proof}

\begin{corollary}[Grand-canonical returns]\label{cor:gc}
Under (K1)--(K4), let $\mathbb G_\varepsilon$ be the
grand-canonical law of Section~\ref{sec:continuous}. Put
$C=\{N\ge1,\ \widehat g_N\in\mathcal U\}$ with $\mathcal U$
as in Theorem~\ref{thm:main}, and let
$\mathbb Q_\varepsilon=\mathbb G_\varepsilon(\cdot\mid C)$ whenever
defined. For either rule, using the conserved count on each trajectory,
\[
 \mathbb G_\varepsilon(C)\xrightarrow[\varepsilon\downarrow0]{}1,\qquad
 \mathbb Q_\varepsilon(\tau\le T_\varepsilon)\xrightarrow[\varepsilon\downarrow0]{}0 .
\]
At every fixed $\varepsilon$ for which the conditioning is defined,
$\mathbb Q_\varepsilon(\tau<\infty)=1$. Hence
\[
 \lim_{T\to\infty}\lim_{\varepsilon\downarrow0}
       \mathbb Q_\varepsilon(\tau\le T)=0,\qquad
 \lim_{\varepsilon\downarrow0}\lim_{T\to\infty}
       \mathbb Q_\varepsilon(\tau\le T)=1 .
\]
\end{corollary}
\begin{proof}
Given $N=n\ge1$, the velocities are independent before conditioning
on $C$. Thus the chance of $|H_n-n\bar e|>B\sqrt n$ is at most
$\operatorname{Var}_{g_0}(k)/B^2$ for $B>0$. Disintegrate over
$(N,H_N)$. On $\mathcal I_\varepsilon(B)$ the conditional probabilities
of $C^c$ and of $C\cap\{\tau\le T_\varepsilon\}$ tend to zero
uniformly as $\varepsilon\downarrow0$ at fixed $B$ by Theorem~\ref{thm:main}.
The remaining mass is at most
$1-\pi_\varepsilon(\mathcal S_\varepsilon)+\operatorname{Var}_{g_0}(k)/B^2$.
Let $\varepsilon\downarrow0$ and then $B\to\infty$ before dividing
by $\mathbb G_\varepsilon(C)$ in the return estimate. Recurrence follows on disintegrating
the conditioned law over the same variables.
For sampled observations alone the first two factorial moments
of \cite[Theorem~1]{DHM} suffice directly. Apply them to finitely
many tests defining a basic initial neighbourhood, then to $\phi$
and $1$ at each sample. The union bound gives
$O_{\Delta,\phi,\delta}((1+T_\varepsilon)r_\varepsilon)=o(1)$
as $\varepsilon\downarrow0$ for a sampled return through $T_\varepsilon$.
\end{proof}
\subsection{Proof of Theorem~\ref{thm:info}}\label{sec:meaning}

A return concerns a single trajectory. We now compare laws at a
fixed time. Jaynes \cite[Section~II, (4)]{Jaynes} compares a joint
density with the product of its marginals. Goldstein and Lebowitz
\cite[Section~7, (43)--(45)]{GL} distinguish the conserved ensemble
entropy from the entropy of a macrostate. In the present setting
any unrestricted product of velocity densities gives the exact
energy shell probability zero. This is why we take the relative
entropy with respect to the reconstruction \eqref{eq:reconstruction}
on the shell itself.

\begin{proof}
Take any sequence $\varepsilon\downarrow0$ and any pairs
$(n,e)\in\mathcal I_\varepsilon(B)$ along it. Then $n\to\infty$
and $e/n\to\bar e$ by \eqref{eq:counts}. It suffices to prove the asserted limits along
every such sequence, since a violation of uniformity would persist
along some sequence of pairs.

\emph{Fixed marginals of the evolving gas.}
The flow commutes with permutations of the labels, and $C_e$ is
permutation invariant. Both $P_{e,t}$ and $Q_{e,t}$ are therefore
exchangeable.
For fixed $T$, take any $t_\varepsilon\in[0,T]$. Pass to a subsequence
along which $t_\varepsilon\to t_0$ as $\varepsilon\downarrow0$. Apply
Proposition~\ref{prop:path} to a countable convergence-determining
family of bounded Lipschitz tests. The empirical measure at
$t_\varepsilon$ converges weakly in probability to $\mu_{t_0}$ under
$P_e$ and hence under $Q_e$. Indeed each subsequence admits a further
subsequence with almost sure convergence of all these integrals on a
common product probability space. For either law, exchangeability
identifies the first $k$ labels with sampling without replacement.
Replacing this by sampling from the empirical measure costs at most
$2\|\Psi\|_\infty\binom{k}{2}/n$ by the probability of a repeated index.
Weak convergence of product measures and boundedness give the desired
limit. Since $\mu_{t_\varepsilon}\to\mu_{t_0}$ along this subsequence by (K2),
the subsequence argument
proves \eqref{eq:marginal} for both initial laws.

\emph{Transport of the preparation density.}
For each finite system with $p_e>0$ and every $t\ge0$,
\[
 D(Q_{e,t}\Vert\sigma_e)=D(Q_e\Vert\sigma_e).
\]
Relative to the preparation, the corresponding identity is
\begin{equation}\label{eq:transport}
 \frac1n D(Q_{e,t}\Vert P_e)
 =-\frac{\log p_e}{n}+
      \EE_{Q_e}\big[A_\ell(0)-A_\ell(t)\big].
\end{equation}
To see both identities, recall that the flow at fixed $t$ is invertible modulo $\sigma_e$-null sets.
Velocity reversal retraces each regular collision sequence, and by
invariance the set of configurations in contact at either endpoint
has measure zero. Hence
\[
 \frac{\dd Q_{e,t}}{\dd\sigma_e}
 =\left(\frac{\mathbf1_{C_e}L_e}{p_e}\right)\circ\Phi^{-t}.
\]
Changing variables by $\Phi^t$ in the entropy integral gives the
conservation identity. Since $\log L_e$ is bounded at fixed $n,e$, we have
\[
 \begin{aligned}
 D(Q_{e,t}\Vert P_e)
  &=D(Q_e\Vert\sigma_e)-\int\log L_e\dd Q_{e,t}\\
  &=-\log p_e+\int\log L_e\dd Q_e-\int\log L_e\dd Q_{e,t}.
 \end{aligned}
\]
The additive constant in \eqref{eq:likelihood} cancels between the
two integrals, giving \eqref{eq:transport}. The cost of conditioning
per particle, $-n^{-1}\log p_e$, tends to zero as $\varepsilon\downarrow0$ by \eqref{eq:two}.

Let $\nu_{\varepsilon,t}$ be the velocity projection of
$Q_{e,t}^{(1)}$. Exchangeability gives
$\EE_{Q_e}A_\ell(t)=\int\ell\dd\nu_{\varepsilon,t}$.
For each fixed $t$, \eqref{eq:marginal} and conservation of energy give
\[
 \nu_{\varepsilon,t}\xrightarrow[\varepsilon\downarrow0]{\mathrm{weak}}g_t(v)\dd v,\qquad
 \int |v|^2\dd\nu_{\varepsilon,t}
       =2e/n\xrightarrow[\varepsilon\downarrow0]{}2\bar e=\int |v|^2g_t(v)\dd v .
\]
Subtract the integrals of $\min(|v|^2,R)$ from the second moments.
First let $\varepsilon\downarrow0$ at fixed $R$, then let $R\to\infty$. This gives
\[
 \lim_{R\to\infty}\limsup_{\varepsilon\downarrow0}
 \int (|v|^2-R)_+\dd\nu_{\varepsilon,t}=0.
\]
Thus the squared speeds are uniformly integrable along the sequence.
Since $\ell$ is continuous with at most quadratic growth, we may pass
to the limit $\varepsilon\downarrow0$ in its expectations at times $0$ and $t$.
Equations~\eqref{eq:transport} and \eqref{eq:identity} now give
\[
 \frac1nD(Q_{e,t}\Vert P_e)\xrightarrow[\varepsilon\downarrow0]{}
 m_\ell(0)-m_\ell(t)
 =D(g_t\Vert g_0)+\mathcal H(g_0)-\mathcal H(g_t).
\]

\emph{Reconstruction on an exact energy shell.}
Fix $t\ge0$. The loss frequency including the factor $\alpha$ is
bounded by $C(1+|v|)$ by conservation of mass and energy.
The mild equation in (K2) has an absolutely continuous representative
in time for almost every $v$. Variation of constants and positivity
of the gain term give
$g_t(v)\ge g_0(v)\exp[-Ct(1+|v|)]$ almost everywhere.
Thus (K1) and (K3) imply $|f(v)|\le C_t(1+|v|^2)$ almost everywhere
for $f=\log(g_t/g_0)$. Write $q_{n,t}$ for the energy density
in \eqref{eq:area} formed with $g_t$.

For $n\ge2$ we have $q_{n,t}(e)=q_{1,t}^{*n}(e)$ at \emph{every}
$e>0$. To sample the velocities under $\sigma_e$, rescale $n$
independent standard Gaussian vectors in $\RR^d$ by a common factor
to give total energy $e$. The directions are independent and uniform.
They are independent of the energy fractions $(r_i/e)_{i=1}^n$,
where $r_i=k(v_i)$. These fractions have the Dirichlet law with
parameters $(d/2,\ldots,d/2)$, since the original squared lengths
are independent chi-squared variables with $d$ degrees of freedom.
Thus for $r_n=e-\sum_{i<n}r_i$ the density on the open energy simplex
is $\prod_i A_1(r_i)/A_n(e)$ relative to $\dd r_1\cdots\dd r_{n-1}$.
Multiplication by $A_n(e)$ and angular integration of $\prod_i g_t(v_i)$
give the convolution. The loss bound makes it strictly positive.
Continuity follows from $q_{1,t}\in L^1\cap L^\infty$ and continuity
of translations in $L^1$.
The Gaussian upper bound and the common mean energy
allow the proof of Lemma~\ref{lem:energy} to be applied to $g_t$.
Hence $q_{n,t}(e)\asymp n^{-1/2}$ as $n\to\infty$ at fixed $t$. For each fixed $j$ the density
of the first $j$ velocities of $R_{e,t}$ relative to $g_t^{\otimes j}$
is $q_{n-j,t}(e-\sum_{i=1}^j k(v_i))/q_{n,t}(e)$ for large $n$.
For fixed velocities this ratio tends to one as $n\to\infty$ and
is uniformly bounded, as in Lemma~\ref{lem:energy}. This yields convergence in total
variation and, for $j=1$, convergence of the expectation of $f$
to $\int f g_t\dd v$ by dominated convergence.

Under $R_{e,t}$ the positions are independent of the velocities and
have the position law of $P_e$. Apply \eqref{eq:marginal} at time
zero to these positions and Lemma~\ref{lem:energy} with profile
$g_t$ to any fixed number of velocities. This gives the claimed
product limit, which \eqref{eq:marginal} also gives for $Q_{e,t}$.

\emph{Comparison with the evolved law.}
To use the same test $f$ under $Q_{e,t}$, we must allow for its
possible discontinuities. Let $W$ denote the law of the first $n-1$
velocities under $Q_{e,t}$.
The corresponding marginal of $P_e$ has density at most
$\|q_1\|_\infty/q_n(e)\le C\sqrt n$ relative to $g_0^{\otimes(n-1)}$.
By exchangeability, the chain rule for relative entropy and data processing,
\[
 (n-1)D(\nu_{\varepsilon,t}\Vert g_0)
 \le D(W\Vert g_0^{\otimes(n-1)})
 \le D(Q_{e,t}\Vert P_e)+\log(C\sqrt n)=O(n).
\]
Here $O(n)$ is taken as $n\to\infty$ along the chosen sequence at fixed $t$.
In particular $D(\nu_{\varepsilon,t}\Vert g_0)$ is uniformly bounded.
Applying data processing to the indicator of a set $A$ gives
$\nu_{\varepsilon,t}(A)\log(1/g_0(A))\le
D(\nu_{\varepsilon,t}\Vert g_0)+\log 2$ for $0<g_0(A)<1$, with
$g_0(A)=\int_A g_0\dd v$. Thus these marginals are uniformly
absolutely continuous relative to $g_0\dd v$. The limit $g_t\dd v$
is also absolutely continuous relative to $g_0\dd v$. By Lusin's
theorem and the Tietze extension theorem, a bounded measurable
test agrees with a continuous test
of the same bound outside a set of arbitrarily small $g_0$-measure.
Thus as $\varepsilon\downarrow0$ the integrals converge even for
bounded measurable tests.
Uniform integrability of squared speeds as proved above permits
quadratic growth. Finally,
\[
 \log\frac{\dd R_{e,t}}{\dd P_e}
   =\sum_{i=1}^n f(v_i)+\log\frac{q_n(e)}{q_{n,t}(e)} .
\]
The last term stays bounded as $n\to\infty$ at fixed $B,t$ by the two local limit estimates.
Dividing by $n$ and taking expectations under $R_{e,t}$ gives
$n^{-1}D(R_{e,t}\Vert P_e)\to D(g_t\Vert g_0)$ as $\varepsilon\downarrow0$, completing
\eqref{eq:distinguish}. Under $Q_{e,t}$ the expectation of the normalized
logarithm also tends to $D(g_t\Vert g_0)$ as $\varepsilon\downarrow0$. The exact identity
\[
 \frac1n D(Q_{e,t}\Vert R_{e,t})
 =\frac1n D(Q_{e,t}\Vert P_e)
  -\frac1n\int\log\frac{\dd R_{e,t}}{\dd P_e}\dd Q_{e,t}
\]
therefore gives \eqref{eq:loss}.
\end{proof}

\subsection{Distinguishing the two ensembles}

Equation~\eqref{eq:loss} controls the mean of a log likelihood ratio.
To distinguish the two ensembles from one observation, we show that
each log density per particle concentrates around a different value
under its own law. We use the convention $\|\rho-\widetilde\rho\|_{\rm TV}
=\sup_A|\rho(A)-\widetilde\rho(A)|$, with the supremum over
measurable sets.

\begin{corollary}[Separation in total variation]\label{cor:tv}
Under the assumptions of Theorem~\ref{thm:info}, use the same sets
$\mathcal S_\varepsilon$. For every admissible $B$ and $\mathcal U$
and every fixed $t\ge0$ with $\mathcal H(g_t)<\mathcal H(g_0)$,
\begin{equation}\label{eq:tv}
 \lim_{\varepsilon\downarrow0}\ 
 \inf_{(n,e)\in\mathcal I_\varepsilon(B)}
 \|Q_{e,t}-R_{e,t}\|_{\rm TV}=1 .
\end{equation}
In particular this holds for each fixed $t\ge t_*$.
\end{corollary}

\begin{proof}
Fix $B,\mathcal U,t$ as above. All probability estimates below
are uniform over $\mathcal I_\varepsilon(B)$. Set
$I_j=\mathcal H(g_j)+s(\bar e)$ for $j\in\{0,t\}$ and write
$f_Q=\dd Q_{e,t}/\dd\sigma_e$, $f_R=\dd R_{e,t}/\dd\sigma_e$.
Invariance and invertibility of the flow modulo null sets give
$f_Q\circ\Phi^t=L_e/p_e$ almost surely under $Q_e$.
Since $p_e\to1$ as $\varepsilon\downarrow0$ by \eqref{eq:two}, the convergence under $P_e$
in \eqref{eq:typical} persists after conditioning on $C_e$.
Transporting it by $\Phi^t$ yields
\[
       \frac1n\log f_Q\xrightarrow[\varepsilon\downarrow0]{} I_0
           \quad\text{in }Q_{e,t}\text{-probability}.
\]
For the reconstruction, the normalization in Section~\ref{sec:meaning}
gives
\[
 \frac1n\log f_R
 =\frac1n\log\frac{A_n(e)}{q_{n,t}(e)}
    +\frac1n\sum_{i=1}^n\log g_t(v_i)
 \xrightarrow[\varepsilon\downarrow0]{} I_t\quad\text{in }R_{e,t}\text{-probability}.
\]
Indeed, as $n\to\infty$ the first term tends to $s(\bar e)$ by \eqref{eq:weight}
and $q_{n,t}(e)\asymp n^{-1/2}$. For the second, apply
\eqref{eq:lln} with profile $g_t$ and test $\log g_t$, which is
$g_t$-integrable by the bounds in Section~\ref{sec:meaning}.

Choose $I_t<b<a<I_0$ and let $A_{n,e}=\{f_Q\ge\exp(na)\}$.
Then $Q_{e,t}(A_{n,e})\to1$ as $\varepsilon\downarrow0$ and
$\sigma_e(A_{n,e})\le\exp(-na)$ by normalization. Splitting the
integral of $f_R$ over this set at $\exp(nb)$ gives
\[
 R_{e,t}(A_{n,e})\le
 R_{e,t}\{f_R>\exp(nb)\}+\exp[-n(a-b)]\xrightarrow[\varepsilon\downarrow0]{}0 .
\]
The exponential term vanishes uniformly as $\varepsilon\downarrow0$ by \eqref{eq:counts}.
Since total variation lies between
$Q_{e,t}(A_{n,e})-R_{e,t}(A_{n,e})$ and one, \eqref{eq:tv} follows.
\end{proof}

\section{Discussion}\label{sec:discussion}

\subsection{Recurrence and irreversible relaxation}

Zermelo's objection concerns the same gas before relaxation and
upon its return. Let $\varepsilon\downarrow0$ along any sequence of pairs
$(n,e)\in\mathcal I_\varepsilon(B)$. With $P_e$-probability tending to one,
the initial configuration belongs to a
region occupying at most $\exp(-cn)$ of the energy shell for any
fixed $0<c<2\delta$. The gas leaves that region by $t_*$ and stays
outside it through any fixed deadline $T$. At finite size, almost every trajectory prepared in the
region revisits it infinitely often, at times depending on the
initial configuration.

This distinction between orders of limits resolves the recurrence
objection for the macroscopic events considered here. It also leaves
room for a strict increase in kinetic entropy while microscopic
relative entropy with respect to $\sigma_e$ is conserved.
Theorem~\ref{thm:info} identifies the difference quantitatively.
At each fixed $t\ge t_*$, reconstructing the gas from $g_t$ discards
$\mathcal H(g_0)-\mathcal H(g_t)$ units of information per particle
as $\varepsilon\downarrow0$, even after retaining the energy and exclusion
constraints. Every fixed group of labelled particles has the same
limiting distribution in the two ensembles. By
Corollary~\ref{cor:tv}, however, a set carrying nearly all the
probability of the evolved gas carries vanishing probability in the
reconstructed gas. The distinction is visible in a single full
configuration with probability tending to one as $\varepsilon\downarrow0$.

Our conclusions concern spatially homogeneous preparations of
hard disks and hard spheres. Homogeneity eliminates the transport
term in the kinetic equation. The comparison between neighbouring
energy shells uses the exact velocity and time rescaling
\eqref{eq:speed}. It preserves free flight and the elastic reflection
law. For a smooth interaction potential the same change of time
multiplies acceleration by the square of the dilation factor while
the force at a fixed configuration is unchanged. A transfer at
fixed potential would therefore require a different argument.
\subsection{Joint growth of particle number and observation time}

A natural extension is to prescribe the observation horizon as a
function of system size. Choose $(n,e)\in\mathcal I_\varepsilon(B)$ for each
sufficiently small $\varepsilon$. Let $W_\varepsilon\to\infty$ as
$\varepsilon\downarrow0$ and put
\[
 F_\varepsilon^a(s)=Q_e(\tau^a\le s),
 \qquad a\in\{\mathrm c,\Delta\}.
\]
Each trajectory evolves at its own fixed particle number $n$ and
energy $e$. The comparison is between gases of increasing size
observed for successively longer times.

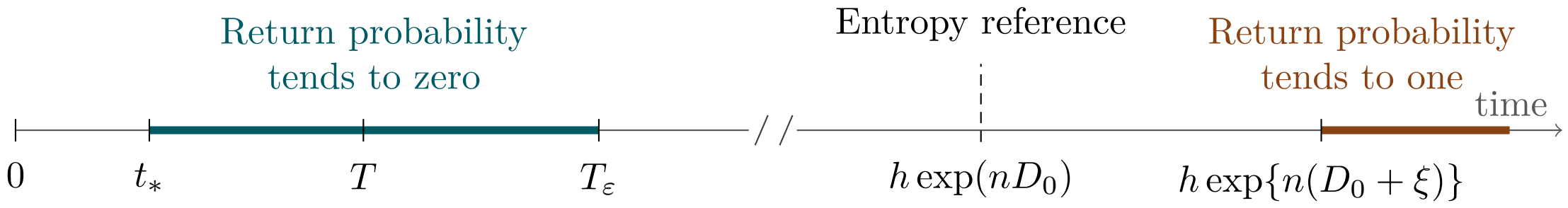
\begin{figure}[htbp]
\centering
\begin{tikzpicture}[x=1cm,y=1cm,font=\small]
\definecolor{kinetic}{RGB}{0,91,100}
\definecolor{late}{RGB}{137,67,19}
\draw[black!65,->] (0,0)--(14.45,0) node[above left] {time};
\draw[kinetic,line width=2.1pt] (1.25,0)--(5.45,0);
\draw[late,line width=2.1pt] (12.2,0)--(13.96,0);
\foreach \x/\txt in {0/0,1.25/t_*,3.25/T,5.45/T_\varepsilon,12.2/{h\exp\{n(D_0+\xi)\}}}
 {\draw (\x,.105)--(\x,-.105) node[below=2pt] {$\txt$};}
\draw[white,line width=5pt] (6.85,0)--(7.3,0);
\foreach \x in {6.91,7.14} \draw[black!75] (\x,-.14)--++(.12,.28);
\draw[densely dashed] (9.02,-.11)--(9.02,.62);
\node[below=4pt] at (9.02,0) {$h\exp(nD_0)$};
\node[kinetic,align=center] at (3.35,.72) {Return probability\\tends to zero};
\node[align=center] at (9.02,.99) {Entropy reference};
\node[late,align=center] at (12.58,.72) {Return probability\\tends to one};
\end{tikzpicture}
\caption{Return probabilities as $\varepsilon\downarrow0$ along the selected
pairs $(n,e)$, conditional on the initial macrostate. The axis is schematic. For small diameter
the kinetic window contains any fixed $T>t_*$. The right-hand bound
holds for each fixed $\xi>0$. The dashed marker is $\exp(nD_0)$ in units of $h$.
The return probability at that deadline is unknown.}
\label{fig:horizons}
\end{figure}

For any fixed $\Delta>0$, let $h=\Delta\lceil t_*/\Delta\rceil$ as
before. The bounds in \eqref{eq:window} have the following consequences for both
observation rules, as illustrated in Figure~\ref{fig:horizons}.
\[
\begin{aligned}
 W_\varepsilon\le T_\varepsilon\ \text{eventually}
 &\quad\Longrightarrow\quad F_\varepsilon^a(W_\varepsilon)\xrightarrow[\varepsilon\downarrow0]{}0,\\
 \liminf_{\varepsilon\downarrow0}\frac{1}{n}
           \log\frac{W_\varepsilon}{h}>D_0
 &\quad\Longrightarrow\quad F_\varepsilon^a(W_\varepsilon)\xrightarrow[\varepsilon\downarrow0]{}1 .
\end{aligned}
\]
For the second implication, choose $\xi>0$ such that
$W_\varepsilon\ge h\exp\{n(D_0+\xi)\}$ eventually. The first regime
reflects the time range of the kinetic estimates, while the second
follows from the invariant volume bound. Neither endpoint identifies
a typical return time.

\paragraph{Intermediate return probabilities.}
At any deterministic $s>t_*$ a first continuous visit requires a
collision at $s$, since the empirical velocity law is locally
constant between impacts, and this has probability zero by invariance
of $\sigma_e$, nullity of the contact set and $Q_e\ll\sigma_e$.
Thus $F_\varepsilon^{\rm c}$ is continuous on $(t_*,\infty)$ and
for fixed $0<p<1$ and $\xi>0$, \eqref{eq:window} gives, for all
sufficiently small $\varepsilon$,
\[
 s_\varepsilon(p):=\inf\{s\ge t_*:F_\varepsilon^{\rm c}(s)\ge p\},
 \qquad F_\varepsilon^{\rm c}(s_\varepsilon(p))=p,\qquad
 T_\varepsilon<s_\varepsilon(p)\le h\exp\{n(D_0+\xi)\}.
\]
The sampled law can jump across $p$ because it is supported on a time lattice.

\paragraph{Growth of return-time quantiles.}
The quantile construction uses the return law itself. The physical
problem is to predict the fraction of trajectories that return for
an observation horizon specified in advance. For instance, the
present estimates leave open whether
$\lim_{\varepsilon\downarrow0}F_\varepsilon^a(cnh)$ exists for fixed $c>0$, corresponding to a
linear relation between system size and observation time.
One question is whether the quantiles share an exponential rate,
\[
 \lim_{\varepsilon\downarrow0}\frac{1}{n}
            \log\frac{s_\varepsilon(p)}{h}=\gamma
 \qquad\text{for every }p\in(0,1)
\]
with a common $\gamma\in[0,D_0]$. If so, comparison with the
quantiles for $p$ close to zero and one would give convergence in
$Q_e$-probability of $n^{-1}\log(\tau^{\rm c}/h)$ to $\gamma$ as $\varepsilon\downarrow0$.
A positive $\gamma$ would imply suppression of returns on every
subexponential horizon. A zero value would leave the linear regime
undecided. Estimating correlations between visits to $C_e$ at fixed
momentum could help distinguish repeated observations of a single
visit from statistically separate returns.

\phantomsection
\section*{Appendix. Strict entropy production for hard disks and spheres}\label{sec:class}
\addcontentsline{toc}{section}{Appendix. Strict entropy production for hard disks and spheres}

\begin{proposition}[A nonempty class in both dimensions]\label{prop:bridge}
Let $d\in\{2,3\}$, $\alpha>0$ and $0<T_1<T_2$. Then
\[
 g_0=\tfrac12(G_{T_1}+G_{T_2}),\qquad
 G_T(v)=(2\pi T)^{-d/2}\exp(-|v|^2/(2T))
\]
satisfies (K1)--(K4). In particular, for all selected particle numbers
one may take $e=n\bar e=dn(T_1+T_2)/4$ in both theorems.
\end{proposition}
\begin{proof}
Write $g_0(v)=h(|v|^2)$ with $h(q)=c_1e^{-a_1q}+c_2e^{-a_2q}$,
where $c_i>0$ and $a_i=1/(2T_i)$. The logarithmic derivative of
$h$ is a weighted mean of $-a_i$ and its derivative is their
strictly positive weighted variance. Thus
\[
 \nabla^2\log g_0(v)=2(\log h)'(|v|^2)I_d+
 4(\log h)''(|v|^2)vv^\top\succeq-T_1^{-1}I_d .
\]

\emph{The angular law.}
For $v\ne w$ put $p=(v-w)/|v-w|$. On $p\cdot\widehat r>0$ change
from the impact normal $\widehat r$ to the outgoing relative direction
$\varsigma=p-2(p\cdot\widehat r)\widehat r$. With $z=p\cdot\varsigma$,
\[
 ((v-w)\cdot\widehat r)_+\dd\widehat r
 =|v-w|\,j_d(z)\dd\varsigma,\qquad
 j_2(z)=\tfrac12\sqrt{(1-z)/2},\qquad j_3(z)=\tfrac14 .
\]
Indeed, if $\vartheta$ is the angle between $p$ and $\widehat r$, the new
polar angle is $\pi-2\vartheta$ and the transverse direction is reversed.
The surface Jacobian is $2(2\cos\vartheta)^{d-2}$, including the two
transverse signs in dimension two. Consequently
$c_d^{\rm ang}:=\int j_d(p\cdot\varsigma)\dd\varsigma$ equals
$2$ for disks and $\pi$ for spheres. Swapping the two outgoing
velocities leaves their product unchanged. We may therefore use
the angular density
\[
 \frac{j_d(z)+j_d(-z)}{c_d^{\rm ang}}\mathbf1_{\{z>0\}}
\]
of integral one and multiply time by $\alpha c_d^{\rm ang}$.

\emph{Existence and the uniform bound.}
The normalized density is bounded and the relative-speed exponent
is one. Thus the cutoff condition (H4) of Lu and Mouhot holds.
Their Theorem~1.5(c),(e) \cite{LM} gives a unique conservative
homogeneous mild solution, continuous in $L^1$.
For $0<a_0<1/(2T_2)$ we have
$g_0\exp(a_0(1+|v|^2))\in L^1\cap L^\infty$.
Theorem~3.1 of Alonso, Gamba and Taskovi\'c \cite{AGT} with
$p=\infty$ and exponential order two gives, after the above time
change, $g_t(v)\le C e^{-a|v|^2}$ for some $C,a>0$ uniformly in
$t\ge0$. The spatially constant extension has zero spatial derivative
and satisfies \cite[(1.17)]{DHM} with any Gaussian exponent $2\beta_{\rm v}<a$.

\emph{Entropy dissipation.}
On a finite interval $[0,T]$ take the representative of the mild
solution that is absolutely continuous in time for almost every $v$.
Intersecting the full-measure velocity sets in (K3) at rational times
and using continuity gives the Gaussian bound for all $t\in[0,T]$
on one full-measure set. The loss frequency before multiplication by
$\alpha$ is $c_d^{\rm ang}\int |v-w|g_t(w)\dd w\le C_1(1+|v|)$
by conservation of mass and energy. Positivity of the gain term gives
$g_t(v)\ge g_0(v)\exp[-\alpha C_1T(1+|v|)]$.
Together with the Gaussian upper bound this yields
$|\log g_t(v)|\le C_T(1+|v|^2)$. Energy conservation in each collision
bounds both gain and loss by $C_2(1+|v|)e^{-a|v|^2}$.
These estimates justify the chain rule for $g_t\log g_t$ under
the integral. For $0\le s<t$ we obtain
\[
 \begin{aligned}
 \mathcal H(g_t)-\mathcal H(g_s)&=-\alpha\int_s^t\mathcal D(g_r)\dd r,\\
 \mathcal D(g)&=\tfrac14\int ((v-w)\cdot\widehat r)_+
 (g'g_*'-gg_*)\log\frac{g'g_*'}{gg_*}\dd\widehat r\dd w\dd v .
 \end{aligned}
\]
Here $g=g(v)$, $g_*=g(w)$ and primes indicate the corresponding
post-collision velocities. Indeed mass conservation removes the
constant in the derivative of $g\log g$. Exchanging the particles
and reversing the collision, each accompanied by $\widehat r\mapsto-\widehat r$,
preserve the weighted measure and give the symmetrized formula.

For $v=r e_1$, $w=0$, $r>0$, choose $\varsigma$ perpendicular to
$e_1$. Both outgoing squared speeds equal $r^2/2$. Strict convexity
of $\log h$ gives $h(r^2)h(0)>h(r^2/2)^2$. This inequality persists
on an open set with positive collision weight, so $\mathcal D(g_0)>0$.
The integrand is dominated on $[0,T]$ by a constant times
$|v-w|(1+|v|^2+|w|^2)e^{-a(|v|^2+|w|^2)}$.
As $t\downarrow0$, $g_t$ converges to $g_0$ at almost every velocity and,
by the collision change of variables, at all four velocities for almost
every collision triple. Dominated convergence gives
$\mathcal D(g_t)\to\mathcal D(g_0)$ as $t\downarrow0$.
The entropy identity therefore gives a strict initial decrease and
monotonicity thereafter.
\end{proof}

\section*{Statements and declarations}
\paragraph{Acknowledgements.}
Hossein Gorji thanks No\'e Stauffer for insightful discussions on the
physical significance of the noncommutation of the Boltzmann--Grad
and long-time limits, particularly in relation to the coexistence
of microscopic recurrence and macroscopic irreversibility.
\paragraph{Data availability.}
No datasets were generated or analysed in this theoretical study.

\paragraph{Proof development and use of artificial intelligence.}
The authors used LLMs to 
look for gaps in the proofs, literature
searches and language editing. The authors are responsible
for the mathematical arguments, references and final text.



\begin{thebibliography}{99}
\urlstyle{same}
\fontsize{9.5pt}{11.1pt}\selectfont\raggedright
\setlength{\parsep}{0pt}\setlength{\itemsep}{1.4pt plus .6pt minus .7pt}
\bibitem{AGT} R. Alonso, I. M. Gamba, M. Taskovi\'c,
\emph{Exponentially-tailed regularity and decay rate to equilibrium
for the Boltzmann equation}, Nonlinear Anal. 262 (2026), 113920.
\href{https://doi.org/10.1016/j.na.2025.113920}{doi:\nolinkurl{10.1016/j.na.2025.113920}}.
Theorem~3.1 in \href{https://arxiv.org/abs/1711.06596v2}{arXiv:1711.06596v2}.
\bibitem{BH} R. Bellman, T. Harris,
\emph{Recurrence times for the Ehrenfest model}, Pacific J. Math. 1
(1951), 179--193. \url{https://msp.org/pjm/1951/1-2/pjm-v1-n2-p03-s.pdf}.
\bibitem{BGSSLD} T. Bodineau, I. Gallagher, L. Saint-Raymond, S. Simonella,
\emph{Statistical dynamics of a hard sphere gas: fluctuating Boltzmann equation and large deviations},
Ann. of Math. 198 (2023), 1047--1201. \href{https://doi.org/10.4007/annals.2023.198.3.3}{doi:\nolinkurl{10.4007/annals.2023.198.3.3}}.
Theorem~3 in
\href{https://arxiv.org/pdf/2008.10403v2}{arXiv:2008.10403v2}.
\bibitem{BGSScluster} T. Bodineau, I. Gallagher, L. Saint-Raymond, S. Simonella,
\emph{Cluster expansion for a dilute hard sphere gas dynamics},
J. Math. Phys. 63 (2022), 073301. \href{https://doi.org/10.1063/5.0091199}{doi:\nolinkurl{10.1063/5.0091199}}.
Estimate (37) in \href{https://arxiv.org/pdf/2205.04110v1}{arXiv:2205.04110v1}.
\bibitem{BGSSeq} T. Bodineau, I. Gallagher, L. Saint-Raymond, S. Simonella,
\emph{Long-time derivation at equilibrium of the fluctuating Boltzmann equation},
Ann. Probab. 52 (2024), 217--295. \href{https://doi.org/10.1214/23-AOP1656}{doi:\nolinkurl{10.1214/23-AOP1656}}.
Theorem~1.3 and Remark~1.2 in
\href{https://arxiv.org/pdf/2201.04514v1}{arXiv:2201.04514v1}.
\bibitem{BGSSsurvey} T. Bodineau, I. Gallagher, L. Saint-Raymond, S. Simonella,
\emph{Derivation of the Boltzmann equation from hard-sphere dynamics
(after Y. Deng, Z. Hani, and X. Ma)}, \href{https://arxiv.org/html/2602.04407v2}{arXiv:2602.04407v2} (14 October 2026),
Theorem~4.1 and Section~5.
\bibitem{Boltz1872} L. Boltzmann,
\emph{Weitere Studien \"uber das W\"armegleichgewicht unter Gasmolek\"ulen},
Sitzungsber. Kais. Akad. Wiss. Wien, Math.-Naturwiss. Cl. 66 (1872), 275--370.
\bibitem{Boltz1896} L. Boltzmann,
\emph{Entgegnung auf die w\"armetheoretischen Betrachtungen des Hrn. E. Zermelo},
Ann. Phys. 293 (1896), 773--784.
\href{https://doi.org/10.1002/andp.18962930414}{doi:\nolinkurl{10.1002/andp.18962930414}}.
\bibitem{CCLRLV} E. A. Carlen, M. C. Carvalho, J. Le Roux, M. Loss, C. Villani,
\emph{Entropy and chaos in the Kac model}, Kinet. Relat. Models 3
(2010), 85--122.
\href{https://doi.org/10.3934/krm.2010.3.85}{doi:\nolinkurl{10.3934/krm.2010.3.85}}.
Theorem~9 in \href{https://arxiv.org/pdf/0808.3192}{arXiv:0808.3192v1}.
\bibitem{Carra} K. Carrapatoso,
\emph{Quantitative and qualitative Kac's chaos on the Boltzmann's sphere},
Ann. Inst. H. Poincar\'e Probab. Statist. 51 (2015), 993--1039.
\href{https://doi.org/10.1214/14-AIHP612}{doi:\nolinkurl{10.1214/14-AIHP612}}.
\bibitem{DBP} S. De Bi\`evre, P. E. Parris, \emph{A rigourous demonstration of the validity of Boltzmann's scenario for the spatial homogenization of a freely expanding gas and the equilibration of the Kac ring}, J. Stat. Phys. 168 (2017), 772--793. Theorem~4.1 and Section~6 in \href{https://arxiv.org/pdf/1701.00116v2}{arXiv:1701.00116v2}.
\bibitem{DL} N. Dekkers, K. Landsman, \emph{Irreversibility and randomness},
Philosophy of Physics 4(1), Article~11 (2026).
\href{https://doi.org/10.31389/pop.342}{doi:\nolinkurl{10.31389/pop.342}}.
Sections~2, 5--6 in \href{https://arxiv.org/pdf/2512.20421v3}{arXiv:2512.20421v3} (2 September 2026).
\bibitem{DZ} A. Dembo, O. Zeitouni,
\emph{Large Deviations Techniques and Applications}, 2nd ed.,
Springer, Berlin (2010), Lemma~6.2.13.
\href{https://doi.org/10.1007/978-3-642-03311-7}{doi:\nolinkurl{10.1007/978-3-642-03311-7}}.
\bibitem{DengICM} Y. Deng, \emph{Hilbert's Sixth Problem: Particles and Waves},
Proceedings of the International Congress of Mathematicians 2026, Vol.~5,
264--284 (2026), Theorems~3.1--3.2 and Section~4.
\href{https://doi.org/10.1137/25M1804406}{doi:\nolinkurl{10.1137/25M1804406}}.
\bibitem{DHMfull} Y. Deng, Z. Hani, X. Ma,
\emph{Long time derivation of the Boltzmann equation from hard sphere dynamics},
\href{https://arxiv.org/abs/2408.07818v4}{arXiv:2408.07818v4} (2026).
\bibitem{DHM} Y. Deng, Z. Hani, X. Ma,
\emph{Hilbert's Sixth Problem: derivation of fluid equations via Boltzmann's kinetic theory},
\href{https://arxiv.org/html/2503.01800v1}{arXiv:2503.01800v1} (2025), Theorem~1,
Definitions~1.1 and~1.3, Proposition~1.2 and equations (1.13), (1.15)--(1.18).
\bibitem{DRMN} W. De Roeck, C. Maes, K. Neto\v{c}n\'y,
\emph{H-Theorems from Macroscopic Autonomous Equations},
J. Stat. Phys. 123 (2006), 571--584.
\href{https://arxiv.org/pdf/cond-mat/0508089v2}{arXiv:cond-mat/0508089v2}.
\bibitem{GST} I. Gallagher, L. Saint-Raymond, B. Texier,
\emph{From Newton to Boltzmann: Hard Spheres and Short-Range Potentials},
Zurich Lectures in Advanced Mathematics, European Mathematical Society,
Zurich (2014). \href{https://doi.org/10.4171/129}{doi:\nolinkurl{10.4171/129}}.
Remark~2.2.1 and Proposition~4.1.1 in
\href{https://arxiv.org/pdf/1208.5753v2}{arXiv:1208.5753v2}.
\bibitem{GL} S. Goldstein, J. L. Lebowitz,
\emph{On the (Boltzmann) entropy of non-equilibrium systems},
Physica D 193 (2004), 53--66. \href{https://arxiv.org/abs/cond-mat/0304251v2}{arXiv:cond-mat/0304251v2}.
\bibitem{Jaynes} E. T. Jaynes,
\emph{Gibbs vs Boltzmann Entropies},
Am. J. Phys. 33 (1965), 391--398. \href{https://doi.org/10.1119/1.1971557}{doi:\nolinkurl{10.1119/1.1971557}}.
\bibitem{Kac1947} M. Kac,
\emph{On the notion of recurrence in discrete stochastic processes},
Bull. Amer. Math. Soc. 53 (1947), 1002--1010.
\href{https://doi.org/10.1090/S0002-9904-1947-08927-8}{doi:\nolinkurl{10.1090/S0002-9904-1947-08927-8}}.
\bibitem{Lanford1975} O. E. Lanford III,
\emph{Time evolution of large classical systems}, in J. Moser (ed.),
\emph{Dynamical Systems, Theory and Applications}, Lecture Notes
in Physics 38, Springer, Berlin (1975), 1--111.
\href{https://doi.org/10.1007/3-540-07171-7_1}{doi:\nolinkurl{10.1007/3-540-07171-7_1}}.
\bibitem{Lanford1976} O. E. Lanford III,
\emph{On a derivation of the Boltzmann equation},
Ast\'erisque 40 (1976), 117--137.
\url{https://www.numdam.org/item/AST_1976__40__117_0/}.
\bibitem{Loschmidt1876} J. Loschmidt,
\emph{\"Uber den Zustand des W\"armegleichgewichtes eines Systems
von K\"orpern mit R\"ucksicht auf die Schwerkraft. I},
Sitzungsber. Kais. Akad. Wiss. Wien, Math.-Naturwiss. Cl.,
II. Abt. 73 (1876), 128--142.
\bibitem{LM} X. Lu, C. Mouhot,
\emph{On measure solutions of the Boltzmann equation, part I:
Moment production and stability estimates}, J. Differential Equations
252 (2012), 3305--3363.
\href{https://doi.org/10.1016/j.jde.2011.10.021}{doi:\nolinkurl{10.1016/j.jde.2011.10.021}}.
Theorem~1.5(c),(e) in \href{https://arxiv.org/abs/1102.0373v2}{arXiv:1102.0373v2}.
\bibitem{MNS} C. Maes, K. Neto\v{c}n\'y, B. Shergelashvili,
\emph{A Selection of Nonequilibrium Issues}, in R. Koteck\'y (ed.),
\emph{Methods of Contemporary Mathematical Statistical Physics},
Lecture Notes in Mathematics 1970, Springer, Berlin (2009), 247--306;
arXiv:math-ph/0701047v1, Sections~12.1--12.2. \href{https://doi.org/10.1007/978-3-540-92796-9_6}{doi:\nolinkurl{10.1007/978-3-540-92796-9_6}}.
\bibitem{Petrov} V. V. Petrov,
\emph{On local limit theorems for the sums of independent random variables},
Theory Probab. Appl. 9 (1964), 312--320.
\href{https://doi.org/10.1137/1109044}{doi:\nolinkurl{10.1137/1109044}}.
Theorem~3 in the Russian original, Teor. Veroyatnost. i Primenen.
9 (1964), 343--352, p.~344. \url{https://www.mathnet.ru/eng/tvp380}.
\bibitem{Poincare1890} H. Poincar\'e,
\emph{Sur le probl\`eme des trois corps et les \'equations de la dynamique},
Acta Math. 13 (1890), 1--270.
Part~I, Chap.~II, \emph{Th\'eorie des invariants int\'egraux},
46--88, \href{https://doi.org/10.1007/BF02392508}{doi:\nolinkurl{10.1007/BF02392508}}.
See \S8, Th\'eor\`eme~I and its corollary, 69--72.
\bibitem{VO} M. Viana, K. Oliveira, \emph{Foundations of Ergodic Theory},
Cambridge University Press, Cambridge (2016).
Chap.~1, \emph{Recurrence}, Theorems~1.2.1--1.2.2.
\href{https://doi.org/10.1017/CBO9781316422601.002}{doi:\nolinkurl{10.1017/CBO9781316422601.002}}.
\bibitem{WL} Q. Wang, Z. Li,
\emph{The strong Cercignani inequality for the Boltzmann equation
with and without exponential moments},
\href{https://arxiv.org/abs/2612.30248}{arXiv:2612.30248} (2026).
\bibitem{Zermelo1896} E. Zermelo,
\emph{Ueber einen Satz der Dynamik und die mechanische W\"armetheorie},
Ann. Phys. 293 (1896), 485--494.
\href{https://doi.org/10.1002/andp.18962930314}{doi:\nolinkurl{10.1002/andp.18962930314}}.
\end{thebibliography}
\end{document}